\documentclass[11pt]{amsart}
\usepackage[margin=1in,headheight=15pt]{geometry}
\usepackage{amsmath,amssymb,amsthm,mathtools,mathrsfs}
\usepackage[T1]{fontenc}
\usepackage[utf8]{inputenc}
\usepackage{lmodern}
\usepackage{microtype,enumitem,booktabs,capt-of}
\usepackage[colorlinks=true,linkcolor=black,citecolor=black,urlcolor=blue]{hyperref}
\usepackage{tikz}
\usetikzlibrary{arrows.meta,positioning,calc,decorations.markings}
\definecolor{proofblue}{RGB}{35,73,103}
\definecolor{prooforange}{RGB}{168,87,31}
\setlist{itemsep=3pt,topsep=5pt}
\numberwithin{equation}{section}
\newtheorem{thm}{Theorem}[section]
\newtheorem{prop}[thm]{Proposition}
\newtheorem{lem}[thm]{Lemma}
\newtheorem{cor}[thm]{Corollary}
\theoremstyle{definition}
\newtheorem{defn}[thm]{Definition}
\newtheorem{rk}[thm]{Remark}
\newtheorem{conj}[thm]{Conjecture}
\newcommand{\Z}{\mathbb Z}\newcommand{\R}{\mathbb R}\newcommand{\C}{\mathbb C}
\newcommand{\bfC}{\mathbf C}\newcommand{\mfC}{\mathfrak C}

\newcommand{\cE}{\mathcal E}\newcommand{\cB}{\mathcal B}\newcommand{\cH}{\mathcal H}
\newcommand{\dd}{\mathrm d}
\newcommand{\reg}{\operatorname{reg}}\newcommand{\sing}{\operatorname{sing}}
\newcommand{\supp}{\operatorname{supp}}\newcommand{\dist}{\operatorname{dist}}
\newcommand{\Cone}{\operatorname{Cone}}\newcommand{\Spec}{\operatorname{Spec}}
\newcommand{\tr}{\operatorname{tr}}\newcommand{\Vol}{\operatorname{Vol}}
\newcommand{\graph}{\operatorname{graph}}
\newcommand{\norm}[1]{\left\|#1\right\|}
\hypersetup{pdftitle={Regularity of Exact Special Lagrangians near Stable Cylindrical Cones},pdfauthor={Guoran Ye}}
\begin{document}
\title[Exact special Lagrangians near stable cylindrical cones]{Regularity of Exact Special Lagrangians\\near Stable Cylindrical Cones}
\author{Guoran Ye}
\begin{abstract}
    Let $\bfC$ be a multiplicity-one special Lagrangian cone in $\C^m$, $m\geq3$, with smooth, embedded, connected link, stable in the sense of Joyce~\cite{joyce2003specialV}. For instance, $\bfC$ can be the Harvey--Lawson $T^2$ cone in $\C^3$. We prove the following regularity result for the cylindrical cone $\mfC=\R^k\times\bfC$: if an exact special Lagrangian current $N$ is sufficiently close to $\mfC$ weakly as currents in $B_2$, then its singular set is a small $C^{1,\alpha}$ graph over the singular axis $S=\R^k\times\{0\}$. Each singular point has a unique tangent cone which is a rotation of $\mfC$, and these rotations vary H\"older-continuously on the singular set.
\end{abstract}
\maketitle

\section{Introduction}\label{sec:introduction}

Special Lagrangian submanifolds of $\C^n$ are calibrated, and therefore volume-minimizing~\cite{HL}. Since the defining calibration condition makes sense for any integral current and is closed under weak limits, the natural weak objects are special Lagrangian integral currents. We work with \emph{exact} special Lagrangian currents, those on which the Liouville form has a potential. Analytically, exactness simplifies the deformation problem, as it makes the special Lagrangian graph equation scalar. Moreover, exact deformations are Hamiltonian isotopic, which makes them natural in the conjectural picture of Thomas--Yau and Joyce~\cite{TY,JoyceConj} in which Lagrangians are studied within a fixed Hamiltonian isotopy class.

This paper studies such currents near the simplest singularity model with non-isolated singularities, a \emph{cylindrical cone}
\[
    \mfC=\R^k\times\bfC,\qquad \bfC=\Cone(\Sigma)\subset\C^m,\qquad k\geq1,\quad m\geq3,
\]
where $\bfC$ is a special Lagrangian cone which is smooth away from the origin. The singular set of $\mfC$ is the $k$-plane $S=\R^k\times\{0\}$. We address the following sequence of questions.
\begin{quote}
\begin{enumerate}
    \item \emph{Let $N$ be a special Lagrangian current which is close to $\mfC$ in a ball. Does $N$ necessarily have singular points in the ball?}
    \item \emph{If so, what does its singular set look like? Must it be modeled by the singular set of $\mfC$, i.e. a $k$-dimensional submanifold, graphical over $S$?}
    \item \emph{If so, must $N$ look like $\mfC$ near each of its singular points, that is, does it have a unique tangent cone there which is a copy of $\mfC$?}
\end{enumerate}
\end{quote}

Without additional assumptions, the answer is no. The Harvey--Lawson cone $\bfC_{\rm HL}\subset\C^3$ over a torus is a limit of smooth special Lagrangians, and the products of these smoothings with $\R^k$ are smooth special Lagrangians converging to $\R^k\times\bfC_{\rm HL}$. These smoothings, however, are not exact: the Liouville form has a nonzero period on them. Within exact currents, this example disappears.

Exactness alone is not enough, because some cones have exact smoothings. For example, a pair of transverse planes $\bfC=P_1\cup P_2$ satisfying the angle criterion of Lawlor and Nance can be smoothed by arbitrarily close Lawlor necks $L_A$~\cite{Lawlor}, and the products $\R^k\times L_A$ are smooth exact special Lagrangians converging to $\mfC$ as $A\to0$. In~\cite{Ye} the author used exact smoothings of this kind to construct exact special Lagrangians near $\mfC$ which are singular, but whose singular points are isolated. In both constructions the existence of an exact smoothing of $\bfC$ is the key, and it is made possible by the fact that the link of $P_1\cup P_2$ is disconnected.

This suggests two conditions on $\bfC$ which rule out exact smoothings. The first is that the link $\Sigma$ be connected. The second is stability in the sense of Joyce~\cite[Definition~3.6]{JoyceII}, a spectral condition, recalled below. Together, they say that the only homogeneous harmonic functions on $\bfC$ of degree at most two apart from the constants are those generated by translations and rotations. Since any exact smoothings must correspond to a sub-quadratic harmonic mode on $\bfC$, a stable cone with connected link has no exact smoothings~\cite[Proposition~18]{LS}. Our main result says that under these two conditions, the answer to all three questions above is yes.

\subsection{The main theorem}
Write $n=k+m$ and
\[
    \C^n=\C^k\times\C^m,\qquad S=\R^k\times\{0\},\qquad T=S^\perp,\qquad \mfC=S\times\bfC,\qquad\bfC=\Cone(\Sigma).
\]
The link $\Sigma\subset S^{2m-1}$ is smooth, compact, connected and embedded, and $\bfC$ is a non-planar special Lagrangian cone of phase zero. We write $\pi_S$ and $\pi_T$ for the orthogonal projections onto $S$ and $T$. We call the affine spaces $u+T$, $u\in S$, the \emph{transverse slices}.

\subsubsection*{Stable cones} A homogeneous function of degree $\mu$ on $\bfC$ is harmonic exactly when its restriction to $\Sigma$ is an eigenfunction of $-\Delta_\Sigma$ with eigenvalue $\mu(\mu+m-2)$. Every special Lagrangian cone carries two families of such functions that correspond to geometric operations. The linear functions on $\C^m$ restrict to harmonic functions of degree one on $\bfC$ (eigenvalue on the link $m-1$); they are the potentials of the translates of $\bfC$. The quadratic functions $\tfrac12\omega(Az',z')$, $z'\in\C^m$, $A\in\mathfrak{su}(m)$, restrict to harmonic functions of degree two (eigenvalue $2m$); they are the potentials of the rotations by $\exp(A)$. Following Joyce~\cite[Definition~3.6]{JoyceII}, we call $\bfC$ \emph{stable} if these are the only homogeneous harmonic functions with degree in $(0,2]$. In terms of the spectrum of the link:
\begin{equation}\tag{SS}\label{eq:SS-intro}
    \Spec(-\Delta_\Sigma)\cap(0,2m)=\{m-1\},\qquad
    \dim\ker(-\Delta_\Sigma-(m-1))=2m,
\end{equation}
and every function in $\ker(-\Delta_\Sigma-2m)$ is the restriction to $\Sigma$ of $\tfrac12\omega(Az',z')$ for some $A\in\mathfrak{su}(m)$. The Harvey--Lawson cone in $\C^3$ is stable~\cite{Haskins,JoyceII,Marshall,CL}.

\subsubsection*{Exact currents} A \emph{special Lagrangian current} in an open set $U\subset\C^n$ is a locally integral $n$-current in $U$ of multiplicity one, without boundary in $U$, and calibrated by $\operatorname{Re}(\dd z_1\wedge\cdots\wedge\dd z_n)$. It is \emph{exact} if there is a smooth function $\beta$ on its regular part $N_{\reg}$ such that $\dd\beta=\tfrac12\lambda|_{N_{\reg}}$, where $\lambda_X(V)=\omega(X,V)$ is the Liouville form. A \emph{weak neighborhood} of $\mfC$ on $B_2$ is a neighborhood of $\mfC$ in the space of exact special Lagrangian currents in $B_2$, with the weak topology of currents.

The density of $\mfC$ along its axis is $\Theta_0=\Vol(\Sigma)/(m\omega_m)$, where $\omega_m$ is the volume of the unit ball in $\R^m$. $\bfC$ is not a plane so $\Theta_0>1$.

\begin{thm}[Regularity near a stable cylinder]\label{lr:thm:main}
    Let $\mfC=S\times\bfC$ be as above, with $\bfC$ stable. There are constants $\alpha\in(0,\tfrac12)$, $b>0$ and $\eta_0>0$, depending only on $\Sigma$ and $k$, with the following property. For every $\eta\in(0,\eta_0]$, there is a weak neighborhood $\mathcal U_\eta$ of $\mfC$ on $B_2$ such that every exact $N\in\mathcal U_\eta$ satisfies:
    \begin{enumerate}
        \item \textup{($C^{1,\alpha}$-graphicality of $\sing N$.)} There is a map $g:B^k_{4/3}\to T$ of class $C^{1,\alpha}$ with $\norm{g}_{C^{1,\alpha}}<\eta$ such that, writing $p(u)=u+g(u)$,
            \begin{equation}\label{lr:eq:sing-graph}
                \sing N\cap B_1=\{p(u):u\in B^k_{4/3}\}\cap B_1.
            \end{equation}
            Moreover, $p(u)$ is the only singular point of $N$ in the slice $u+T$ within distance $b$ from $S$.
        \item \textup{(Persistence of the tangent cone along $\sing N$.)} At each $p(u)$ the current $N$ has density $\Theta_0$ and a unique tangent cone, which is a rotation of the model:
            \begin{equation}\label{lr:eq:tangent-model}
                D_u=G_u\mfC,\qquad G_u\in SU(n),\qquad \norm{G_u-I}<\eta.
            \end{equation}
            Its axis $G_uS$ is the tangent space of $\sing N$ at $p(u)$. The rotations can be chosen so that $u\mapsto G_u$ is of class $C^{0,\alpha}$, with $\norm{G-I}_{C^{0,\alpha}}<\eta$.
    \end{enumerate}
    If moreover $0\in\sing N$ and the tangent cone of $N$ at $0$ is $\mfC$ itself, then $g(0)=0$ and $Dg(0)=0$.
\end{thm}

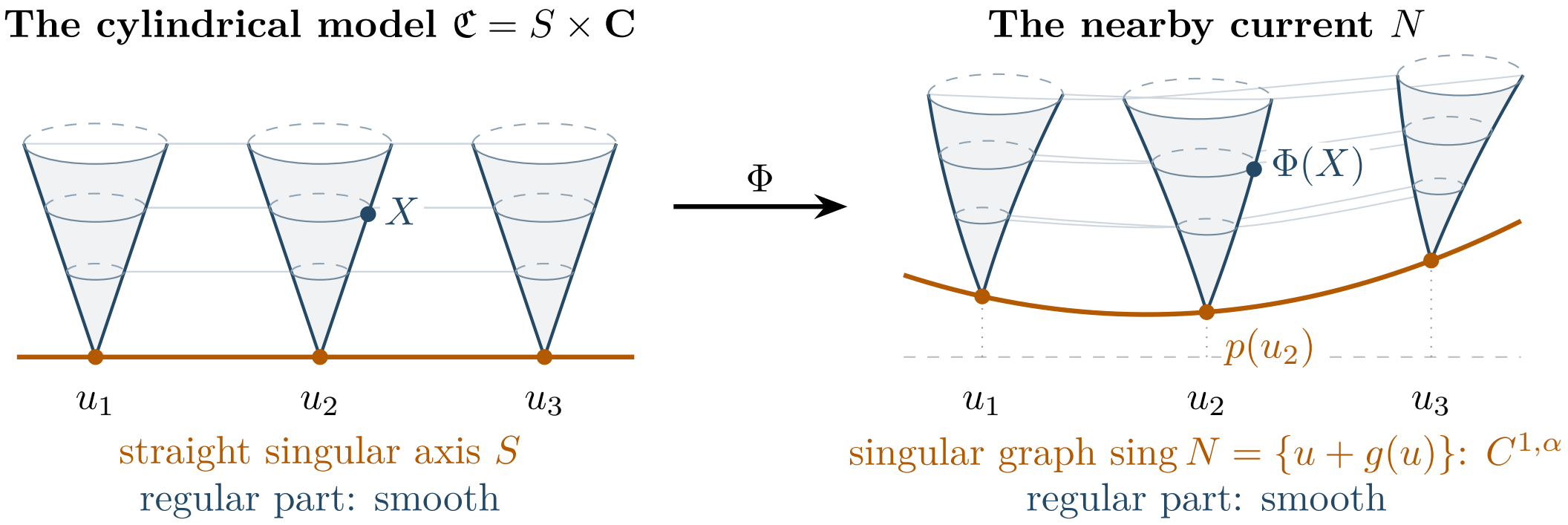
\begin{figure}[ht]
    \centering
    \begin{tikzpicture}[x=1cm,y=1cm,font=\small,>=Stealth]
        \begin{scope}[shift={(0,0)}]
          \node[font=\small\bfseries] at (3,2.94) {The cylindrical model $\mfC=S\times\bfC$};
          \foreach \rr in {.4,.7,1} {
            \draw[proofblue!22] ({1-.64*\rr},{1.9*\rr})--({5-.64*\rr},{1.9*\rr});
            \draw[proofblue!22] ({1+.64*\rr},{1.9*\rr})--({5+.64*\rr},{1.9*\rr});
          }
          \foreach \xx/\ii in {1/1,3/2,5/3} {
            \begin{scope}[shift={(\xx,0)}]
              \fill[proofblue!7] (0,0)--(-.64,1.9)
                arc[start angle=180,end angle=360,x radius=.64,y radius=.18]--cycle;
              \draw[proofblue,thick] (0,0)--(-.64,1.9);
              \draw[proofblue,thick] (0,0)--(.64,1.9);
              \foreach \rr in {.4,.7,1} {
                \draw[proofblue!50,dashed] ({-.64*\rr},{1.9*\rr})
                  arc[start angle=180,end angle=0,x radius={.64*\rr},y radius={.18*\rr}];
                \draw[proofblue!65] ({-.64*\rr},{1.9*\rr})
                  arc[start angle=180,end angle=360,x radius={.64*\rr},y radius={.18*\rr}];
              }
            \end{scope}
            \node[below=5pt] at (\xx,0) {$u_{\ii}$};
          }
          \draw[very thick,orange!70!black] (.3,0)--(5.8,0);
          \foreach \xx in {1,3,5} \fill[orange!70!black] (\xx,0) circle (2pt);
          \fill[proofblue] (3.4288,1.273) circle (2pt);
          \node[anchor=west,fill=white,inner sep=1pt,text=proofblue] at (3.53,1.30) {$X$};
          \node[orange!70!black] at (3,-.86) {straight singular axis $S$};
          \node[text=proofblue] at (3,-1.28) {regular part: smooth};
        \end{scope}
        \draw[very thick,->] (6.15,1.34)--(7.70,1.34);
        \node[above] at (6.92,1.34) {$\Phi$};
        \begin{scope}[shift={(7.9,0)}]
          \node[font=\small\bfseries] at (3,2.94) {The nearby current $N$};
          \draw[dashed,black!25] (.3,0)--(5.8,0);
          \foreach \rr in {.4,.7,1} {
            \draw[proofblue!22] plot[smooth] coordinates {
              ({1-.68*\rr+.20*\rr*\rr},{.54+1.80*\rr})
              ({3-.59*\rr-.15*\rr*\rr},{.40+1.90*\rr})
              ({5-.46*\rr+.16*\rr*\rr},{.86+1.65*\rr})};
            \draw[proofblue!22] plot[smooth] coordinates {
              ({1+.52*\rr+.20*\rr*\rr},{.54+1.80*\rr})
              ({3+.73*\rr-.15*\rr*\rr},{.40+1.90*\rr})
              ({5+.66*\rr+.16*\rr*\rr},{.86+1.65*\rr})};
          }
          \foreach \xx/\yy/\ww/\hh/\ss/\bb/\ii in
            {1/.54/.60/1.80/-.08/.20/1,3/.40/.66/1.90/.07/-.15/2,5/.86/.56/1.65/.10/.16/3} {
            \begin{scope}[shift={(\xx,\yy)}]
              \fill[proofblue!7] (0,0)
                plot[domain=0:1,samples=28] ({(\ss-\ww)*\x+\bb*\x*\x},{\hh*\x})
                arc[start angle=180,end angle=360,x radius=\ww,y radius=.18]
                plot[domain=1:0,samples=28] ({(\ss+\ww)*\x+\bb*\x*\x},{\hh*\x})--cycle;
              \draw[proofblue,thick,domain=0:1,samples=28]
                plot ({(\ss-\ww)*\x+\bb*\x*\x},{\hh*\x});
              \draw[proofblue,thick,domain=0:1,samples=28]
                plot ({(\ss+\ww)*\x+\bb*\x*\x},{\hh*\x});
              \foreach \rr in {.4,.7,1} {
                \draw[proofblue!50,dashed]
                  ({(\ss-\ww)*\rr+\bb*\rr*\rr},{\hh*\rr})
                  arc[start angle=180,end angle=0,x radius={\ww*\rr},y radius={.18*\rr}];
                \draw[proofblue!65]
                  ({(\ss-\ww)*\rr+\bb*\rr*\rr},{\hh*\rr})
                  arc[start angle=180,end angle=360,x radius={\ww*\rr},y radius={.18*\rr}];
              }
            \end{scope}
            \draw[dotted,black!40] (\xx,0)--(\xx,\yy);
            \node[below=5pt] at (\xx,0) {$u_{\ii}$};
          }
          \draw[very thick,orange!70!black,domain=.3:5.8,samples=50]
            plot (\x,{.4+.075*(\x-3)^2+.08*(\x-3)});
          \foreach \xx/\yy in {1/.54,3/.40,5/.86}
            \fill[orange!70!black] (\xx,\yy) circle (2pt);
          \fill[proofblue] (3.421765,1.673) circle (2pt);
          \node[anchor=west,fill=white,inner sep=1pt,text=proofblue] at (3.53,1.70) {$\Phi(X)$};
          \node[orange!70!black,anchor=north west,fill=white,inner sep=1pt] at (3.12,.30) {$p(u_2)$};
          \node[orange!70!black] at (3,-.86) {singular graph $\sing N=\{u+g(u)\}$: $C^{1,\alpha}$};
          \node[text=proofblue] at (3,-1.28) {regular part: smooth};
        \end{scope}
    \end{tikzpicture}
    \caption{Theorem~\ref{lr:thm:main}. The axis $S$ becomes the $C^{1,\alpha}$ graph $\sing N$.}
    \label{lr:fig:theorem-before-after}
\end{figure}

Intuitively, the straight axis of $\mfC$ bends into a $C^{1,\alpha}$ graph, and at every point of this graph one still sees a possibly rotated copy of $\mfC$ as tangent cone. The singular set and the tangent cones along it determine $N$ near the axis to first order, so one can write $N$ as the image of $\mfC$ under a stratified homeomorphism $\Phi$ which is $C^{1,\alpha}$-close to the identity and restricts to $u\mapsto p(u)$ on $S$ (Figure~\ref{lr:fig:theorem-before-after}).

\begin{rk}[Optimal regularity]\label{lr:rk:qualifications}
    We have not tried to optimize $\alpha$. With careful modification, the main results should hold for any $\alpha < \gamma$ where $\gamma$ is the spectral gap \eqref{eq:gap}. Since $G_uS$ is the tangent plane of the graph of $g$, $u\mapsto G_u$ is $C^{0,\alpha}$ exactly corresponds to $g$ is $C^{1,\alpha}$. 
\end{rk}

\begin{rk}[Integrable cross-sections]\label{lr:rk:semistable}
    Stability enters the proof in two ways. Condition \eqref{eq:SS-intro} says that the only homogeneous harmonic functions of degree in $(0,2)$ are the translations, and the second condition says that those of degree two are rotations. The second can be weakened to integrability in the sense of Collins--Li~\cite[Definition~2.2]{CL}, where the harmonic functions of degree two are tangent to a smooth family $\{\bfC_\kappa\}$ of special Lagrangian cones. The tangent cones along the singular set then have the form $G_u(\R^k\times\bfC_{\kappa_u})$. Both parts of the theorem hold with this change. We concentrate on the stable case because it is cleaner, and because the author is not aware of a cone which is covered by the weaker hypotheses but is not stable.
\end{rk}

\begin{rk}[H\"older continuity of the tangent cones]
    That $u\mapsto G_u$ is $C^{0,\alpha}$ can be viewed as a statement saying the tangent cones can only change in a H\"older continuous way along the singular set. In the integrable cross-sections scenario above, $u\mapsto \kappa_u$ also satisfies the same H\"older bound.
\end{rk}

\subsection{Applications}
The theorem applies to any exact current which is weakly close to $\mfC$ at a single scale. Such currents arise by blowing up at a point where $\mfC$ is a tangent cone, or by blowing down an entire current asymptotic to $\mfC$, and the theorem says in particular that the singularity cannot be perturbed away in these cases. The corollaries are immediate from Theorem~\ref{lr:thm:main} and earlier works, and we give their proofs right after the statements.

\begin{cor}[Singular set near a point with a cylindrical tangent cone]\label{lr:cor:original}
    Let $N$ be an exact special Lagrangian current in a neighborhood of $0$, and suppose that one of its tangent cones at $0$ is $\mfC=S\times\bfC$, with $\bfC$ as in Theorem~\ref{lr:thm:main}. Then the tangent cone at $0$ is unique, and there is $\rho>0$, depending on $N$, such that the conclusions of Theorem~\ref{lr:thm:main} hold for $\rho^{-1}N$, with $g(0)=0$ and $Dg(0)=0$. In particular, near $0$ the singular set of $N$ is a $k$-dimensional $C^{1,\alpha}$ submanifold through $0$ with tangent space $S$, and $0$ is not an isolated singular point.
\end{cor}
\begin{proof}
    There are $\rho_i\to0$ with $\rho_i^{-1}N\to\mfC$, so $\rho_i^{-1}N\in\mathcal U_\eta$ for some $i$. Theorem~\ref{lr:thm:main} then applies.
\end{proof}

Collins and Li~\cite{CL} proved that the tangent cone at such a point is unique. Corollary~\ref{lr:cor:original} says much more: the tangent cone at a single point determines the structure of the whole singular set nearby. In particular, the phenomenon of~\cite{Ye}, an isolated singular point with a cylindrical tangent cone, cannot occur when the cross-section is stable with connected link (and non-planar). This confirms~\cite[Conjecture~1.5]{Ye}.

\begin{cor}[Rigidity at infinity]\label{mc:thm:rigidity}
    Let $N$ be an exact special Lagrangian current in $\C^{k+m}$, and suppose that for some sequence $\rho_i\to\infty$ the rescalings $\rho_i^{-1}N$ converge to $\mfC$ locally as currents, where $\mfC$ is as in Theorem~\ref{lr:thm:main}. Then $N=a+\mfC$ for a unique $a\in S^\perp$.
\end{cor}

\begin{proof}
    There are $\rho_i\to\infty$ with $\rho_i^{-1}N\to\mfC$, so $\rho_i^{-1}N\in\mathcal U_\eta$ for some $i$. Theorem~\ref{lr:thm:main} gives a singular point $p$, not necessarily the origin, where $N$ has density $\Theta_0$, the same as the density of its blow-down $\mfC$. By monotonicity centered at $p$, $N-p$ is a cone and therefore equals $\mfC$.
\end{proof}

For cones with an isolated singularity, an exact special Lagrangian current asymptotic to a stable cone with connected link must be a translate of that cone~\cite[Proposition~18]{LS}. Corollary~\ref{mc:thm:rigidity} extends this to cylindrical cones. In the terminology of Edelen--Spolaor~\cite{ES}, these are Bernstein-type rigidity results. We believe that transverse rigidity of $\bfC$ implying cylindrical rigidity of $\mfC=\R^k\times \bfC$ is a more general phenomenon. For example, Lawlor necks $L_A$, $A>0$, are the unique smoothings of a pair of transverse planes $P_1\cup P_2$ among exact special Lagrangians~\cite{IJO},~\cite[Theorem~48]{LS} (also among stationary varifolds~\cite{LiWang}); and the three families of Harvey--Lawson smoothings $L_{1,a},L_{2,a},L_{3,a}$ are the unique special Lagrangian integral varifolds asymptotic to the Harvey--Lawson $T^2$-cone $\bfC_{\rm HL}$~\cite{ImagiGluing}. We thus conjecture the following.

\begin{conj}
    If $N$ is an exact special Lagrangian asymptotic to $\mfC = \R^k\times(P_1\cup P_2)$, then $N$ must be a translate of $\mfC$ or $\R^k\times L_A$.
\end{conj}

\begin{conj}
    If $N$ is a special Lagrangian asymptotic to $\mfC = \R^k\times\bfC_{\rm HL}$, then $N$ must be a translate of $\mfC$ or $\R^k\times L_{i,a}$, $i=1,2,3$.
\end{conj}

Similar results hold in the minimal hypersurface setting. The Hardt--Simon foliations $H_\lambda$~\cite{HS} are the only smoothings of a regular, strictly minimizing, and strictly stable minimal hypercone $\bfC$~\cite{SimonSolomon,ES}, and $\R^k\times H_\lambda$
are the only one-sided smoothings of $\R^k\times \bfC$~\cite{SimonLiouv,EdSz}.

\subsubsection*{Stability of cylindrical cones}
Stability in the sense of Joyce is a spectral condition, and its name is justified by the fact that a stable cone with connected link survives every small perturbation among exact special Lagrangian currents. For cylindrical cones, on the spectral side, separation of variables (Lemma~\ref{mc:lem:stable-cylinder}) shows that the homogeneous harmonic functions of degree at most two on $\mfC=\R^k\times\bfC$ are generated by constants, translations, and rotations if the same holds on $\bfC$. On the geometric side, Theorem~\ref{lr:thm:main} shows that if $\bfC$ is stable with connected link, then the singularity model $\mfC$ survives every small perturbation among exact special Lagrangian currents. Agreement of both points of view therefore suggests the following definition.

\begin{defn}[Stability for cylindrical cones]
    The cone $\mfC=\R^k\times\bfC$ is \emph{stable} if $\bfC$ is stable.
\end{defn}

This definition clarifies a conjectural picture of Joyce for what cylindrical singularities can persist along Lagrangian mean curvature flow~\cite[Principle~3.18(a), p.~40]{JoyceConj}. Indeed, Joyce's Lagrangian mean curvature flow program is an important motivation of this paper.

\begin{cor}[The Harvey--Lawson cylinder]\label{cor:torus-intro}
    Let $\bfC_{\rm HL}\subset\C^3$ be the Harvey--Lawson cone over the flat torus and let $k\geq1$. Then Theorem~\ref{lr:thm:main} applies to $\mfC_{\rm HL}=\R^k\times\bfC_{\rm HL}$. In particular, no sequence of smooth exact special Lagrangians in $B_2$ converges to $\mfC_{\rm HL}$ as currents.
\end{cor}
\begin{proof}
    The link of $\bfC_{\rm HL}$ is a connected and $\bfC_{\rm HL}$ is stable~\cite{Haskins,JoyceII,Marshall}, so Theorem~\ref{lr:thm:main} applies.
\end{proof}

Higher-dimensional Harvey--Lawson cones~\cite{Haskins,JoyceII,Marshall} are not stable, hence lie out of the scope of our result. More examples of stable cones include the cones over $\mathrm{SU}(3)/\mathrm{SO}(3)$, $\mathrm{SU}(3)$, $\mathrm{SU}(6)/\mathrm{Sp}(3)$ and $E_6/F_4$~\cite[Theorem~2.1(2)]{Ohnita}, and their products with $\R^k$ are stable cylindrical cones.

\subsection{Relation to earlier work}
While the regularity theory of special Lagrangian singularities modeled on regular cones is well understood, thanks to the work of Joyce~\cite{JoyceI,JoyceII,joyce2003specialV} and others, special Lagrangian singularity models with larger singular sets are much less studied. Recent developments include the uniqueness of certain cylindrical tangent cones by Collins and Li~\cite{CL} and the uniqueness of tangent cones with immersed links by Li~\cite{Li26}.

\emph{Regularity theory and the structure of singular sets.} In minimal submanifold theory, there are close analogues of our result showing that the singular set of certain singularity types is a submanifold. Colombo, Edelen and Spolaor showed $C^{1,\alpha}$ regularity of the singular set for minimal varifolds near cylindrical cones whose transverse slices belong to a class of polyhedral cones~\cite{CES}. De Lellis, Minter, and Skorobogatova obtained local $C^{1,\alpha}$ regularity and unique cylindrical tangent cones on the $(n-1)$-stratum for area-minimizing $n$-currents modulo $q$~\cite{DLMSq}. In other cases, the singular set is only shown to be contained in some submanifold. Simon~\cite{Simon93} showed countable rectifiability of the singular set of certain integrable cylindrical singularities. Naber and Valtorta proved countable $k$-rectifiability of the $k$-stratum for stationary varifolds and showed that at $\mathcal H^k$-almost every point of that stratum, all tangent cones split off the same $k$-plane~\cite{NV}. We also note a parabolic comparison. Sun, Wang and Xue showed that, outside a lower dimensional set, the cylindrical singular locus of mean curvature flow is locally contained in a $k$-dimensional $C^{2,\alpha}$ submanifold~\cite{SWXReg}.

\emph{Existence theory of cylindrical type singularities.} The counterpart of the regularity theory is the existence theory of cylindrical type singularities. The author constructed isolated special Lagrangian singularities with cylindrical tangent cones~\cite{Ye}. Sz\'ekelyhidi constructed isolated singularities for area-minimizing hypersurfaces with cylindrical tangent cones~\cite{SzExamples}. Moreover, for suitable smooth ambient metrics, Simon~\cite{SimonClosed} constructed strictly stable minimal hypersurfaces whose singular sets are arbitrary closed subsets of a cylindrical axis. These constructions show the opposite phenomenon of the persistence of the singular axis in this paper. Mazzeo and Parker constructed non-product minimal submanifolds with smoothly varying cylindrical singularities~\cite{NonProduct}. This existence result locally resembles the phenomenon shown in Figure~\ref{lr:fig:theorem-before-after}, albeit under a different setting.

\subsection{Strategy of the proof}\label{sec:outline}
Briefly, the argument follows the growth decay estimates method developed by Allard--Almgren~\cite{AA} when proving uniqueness of regular tangent cones for minimal submanifolds and first adapted by Simon~\cite{Simon93} in a cylindrical setting. Weak closeness is converted into some quantitative error; the error improves by a fixed factor after translating and rotating the model; iterating this with a moving center produces one singular point in \emph{every} transverse slice, with a decay rate \emph{uniform} for all slices; and this uniformity makes the singular set a $C^{1,\alpha}$ graph. The steps with most novelty are the running of the iteration uniformly in all transverse slices at once and its consequences.

\subsubsection*{The setting of Collins--Li} Away from the axis $S$, a special Lagrangian current $N$ close to $\mfC$ is the graph of the differential of a potential $f$ over $\mfC$, and $f$ solves a perturbation of Laplace's equation. Near $S$ there is no such description. Collins and Li get around this by using, near the axis, functions which are harmonic on $N$ itself: the Liouville potential $\beta$, which exists because $N$ is exact, and the coordinates $y_j=\operatorname{Im}z_j$, $j\leq k$, which vanish on $\mfC$. Their gradients measure exactly how far $N$ is from being conical and from being invariant along $S$:
\[
    |\nabla^N\beta|=\tfrac12|X^\perp|,\qquad|\nabla^Ny_j|=|(\partial_{x_j})^\perp|.
\]
On the graphical part they are tied to the potential by
\[
    y=-\nabla_xf,\qquad \beta=f-\tfrac12R\,\partial_Rf,\qquad R=|X|.
\]

\subsubsection*{Step 1: from weak to quantitative closeness (Section~\ref{mc:sec:initial})} We measure the closeness of $N$ to $\mfC$ at scale $\rho$ by a single scale-invariant quantity, called the error, defined schematically by $\cE(N,\rho) = \norm{f}_{L^2} + \norm{\beta}_{L^2} + \norm{y}_{L^2}$ inside a ball of radius $O(\rho)$ (see \eqref{mc:eq:error} for the precise definition). The first step is to show that weak closeness to $\mfC$ on $B_2$ implies that $N$ is admissible with small error at every point of the axis in $B_{3/2}$. It turns weak convergence, which is soft, into a quantitative convergence on which one can do analysis, and everything afterwards is estimated in terms of $\cE$.

Having only one quantity rather than separate controls for $f$ and for $\beta$ and $y$, and dropping any a priori volume assumptions, also streamlines the iteration: in~\cite{CL} one has to distinguish which single quantity within $f$, $\beta+y$, and volume excess, dominates, and here this case distinction disappears. The proof of~\cite[Theorem~1.1]{CL} already assumes such a weak to quantitative implication. We supplement a proof to make the following explicit: To pass to the linearized problem on $\mfC$, non-concentration of the error near the axis is required. The non-concentration of $\norm{\beta}_{L^2}+\norm{y}_{L^2}$ is proved in Section~\ref{mc:sec:weak-to-error} and the non-concentration of $\norm{f}_{L^2}$ from the previous by quantitative graphical propagation~{\cite[Proposition~3.5]{CL}}.

\subsubsection*{Step 2: improvement of the error (Section~\ref{mc:sec:improvement})} With the desired non-concentration, if $N_i\to\mfC$ and $e_i=\cE(N_i,1)\to0$, then $f_i/e_i$ converges to a harmonic function $h$ on $\mfC$ with finite energy and can therefore be expanded in homogeneous modes of non-negative degrees. A term of degree $d$ contributes an amount proportional to $s^{d-2}$ to the error at scale $s$, so terms of degree larger than two decay as $s\to0$, which is what we want, while terms of degree at most two do not. Stability is exactly the statement that terms of degree at most two can all be removed by translations and rotations. Hence the error at a smaller scale $\vartheta$ drops by a fixed factor (Proposition~\ref{mc:prop:improvement}):
\[
    \cE(N',1)\leq\tfrac14\,\cE(N,1),\qquad N'=\vartheta^{-1}\exp(-A)(N-a).
\]
\begin{center}
    \begin{tabular}{@{}llll@{}}
        \toprule
        degree & harmonic function on $\mfC$ & geometric meaning & size at scale $s$\\\midrule
        $0$ & constants & normalization of $\beta$ and $f$ & $s^{-2}$\\
        $1$ & $\omega(a,X)$, $a\in S^\perp$ & translation of $\mfC$ by $a$ & $s^{-1}$\\
        $2$ & $\tfrac12\omega(AX,X)$, $A\in\mathfrak{su}(n)$ & rotation of $\mfC$ by $\exp A$ & $1$\\
        $\geq2+\gamma$ & & & $\leq s^{\gamma}$\\
        \bottomrule
    \end{tabular}
    \captionof{table}{The harmonic modes of degree at most two on $\mfC$ for a stable $\bfC$.}
    \label{tab:intro-modes}
\end{center}

In~\cite{CL}, the base point is given: it is a point at which $\mfC$ is a tangent cone, so that the density of $N$ at that point equals that of $\mfC$. This allows them to control \emph{all} terms of degree less than two in the expansion of $h$ by the volume excess at that point, through the monotonicity formula. No a priori singular point of $N$ is given to us. A term of degree one must then be removed by moving the center, and a term of degree in $(0,2)$; this is why \eqref{eq:SS-intro} is assumed.

\begin{rk}[The degree $0$ term]
    Zero is the lowest degree above the indicial gap $(2-m,0)$ for $\Delta_{\bfC}$. Since we assumed the transverse link $\Sigma$ is connected, the degree zero term is a single constant which has no geometric meaning. However, for disconnected links, the constants of different components can differ, and the differences between these constants correspond to the infinitesimal smoothing such as the Lawlor neck. For minimal hypersurfaces, the modes of lowest degree above the indicial gap of the Jacobi operator correspond to the Hardt--Simon foliation. In both cases, these smoothings
    support counterexamples to the preservation of the singular axis~\cite{Ye,SzExamples}.
\end{rk}

\subsubsection*{Step 3: a singular point in every slice (Section~\ref{mc:sec:iteration})} This is the main new point. Since no singular point is given, we have to \emph{find} them, and find all of them. Iterating the improvement, the centers $p_j$ move by amounts $|p_{j+1}-p_j|\lesssim\vartheta^je_j$ which decrease geometrically, so they converge, and at their limit $p_\infty$ the rescalings of $N$ converge to a rotation of $\mfC$ (Proposition~\ref{mc:prop:center}). So the iteration produces a singular point of $N$ with a unique tangent cone that is a rotation of $\mfC$, starting only from closeness at one scale. Translations along $S$ do not change $\mfC$, so the translation in each step is only determined modulo the axis. We use this freedom to keep all the centers in a prescribed slice $u+T$ (Remark~\ref{rk:tilted}). Running the iteration independently for each $u\in S$ then gives one singular point $p(u)\in u+T$ for each $u$. Since all the constants depend only on $\Sigma$ and $k$, the estimates at $p(u)$, in particular the decay $\cE\lesssim\varepsilon\,r^{\sigma_0}$ of the error at scale $r$ with $\sigma_0=\log q/\log\vartheta$, are uniform in $u$ (Theorem~\ref{mc:cor:uniform-output}).

\subsubsection*{Step 4: $C^{1,\alpha}$ regularity of the singular set (Section~\ref{mc:sec:iteration})} The second main point is to extract regularity of the singular set from the pointwise information at each $p(u)$. The decay of the error gives two different rates. The centers converge at the rate $|p_\infty-p_j|\lesssim\rho_je_j\sim\rho_j^{1+\sigma_0}$. But the graph over the cylinder at scale $\rho_j$ is only known to exist outside a tube of radius $\rho_j\sqrt{e_j}$ around the axis, so the \emph{other} singular points near $p(u)$ are only known to satisfy
\[
    \dist\bigl(z-p(u),G_uS\bigr)\leq C\sqrt{\varepsilon}\,r^{1+\alpha}\qquad\text{for }z\in\sing N\cap B_r(p(u)),\quad\alpha=\sigma_0/2,
\]
which means they must lie in a cusp shape shown in Figure~\ref{mc:fig:cusp}. Moreover, the constant and power do not depend on $u$. This implies that each slice contains only one singular point near the axis, thus the singular set is graphical, and the estimate immediately gives $C^{1,\alpha}$ regularity of the graph. Finally, comparing the graphical descriptions of $N$ centered at $p(u)$ and at $p(v)$, at a scale comparable to $|u-v|$, shows that the tangent cones are H\"older continuous in $u$ (Section~\ref{lr:sec:graph}).

\subsubsection*{The hypotheses} To summarize where each assumption is used: exactness provides the harmonic function $\beta$; the connectedness of $\Sigma$ ensures that there is a single constant mode removable by normalization; $m\geq3$ makes the axis removable for harmonic functions of finite energy; multiplicity one makes $N$ a single graph away from the axis; and stability identifies the harmonic functions of degree at most two with symmetries.

\subsection{Organization}
Section~\ref{sec:framework} recalls the framework of~\cite{CL}, defines the error, and states the results of~\cite{CL} that we use. Section~\ref{mc:sec:initial} shows that smallness of the error is equivalent to weak closeness, and collects what a small error says about the current. Section~\ref{mc:sec:improvement} proves the improvement step, and Section~\ref{mc:sec:iteration} iterates it and completes the proof of Theorem~\ref{lr:thm:main}. Appendices~\ref{app:mass} and~\ref{app:flux} collect the proofs of some technical lemmas.

\textbf{Acknowledgment.} I want to thank my advisor G\'abor Sz\'ekelyhidi for his constant support and helpful discussions, including providing me access to ChatGPT Pro subscription through the OpenAI's Academic Researchers Program since late September 2026. This work was supported in part by NSF grant DMS-2506325.

\textbf{Timeline and AI Disclosure.}
\textit{Late 2024 to early 2025}: The author was stuck on the construction of isolated cylindrical singularities (eventually completed in~\cite{Ye}), and in turn conjectured the opposite phenomenon: Isolated cylindrical singularities may not exist in some contexts. This was raised as Conjecture 1.5 in~\cite{Ye}, and is proved in this paper as Corollary~\ref{lr:cor:original}. The author started to read~\cite{CL}, the only regularity result on cylindrical singularities for special Lagrangians in the literature, in search of proof strategies.

\textit{Spring 2026}: An earlier proof of Corollary~\ref{lr:cor:original} was developed. Step 1: use a moving-center blow-up scheme (similar to the proof of Theorem 63 in~\cite{LS} but more technical due to the cylindrical setting) to reduce Corollary~\ref{lr:cor:original} to a rigidity statement on exact special Lagrangians asymptotic to $\mfC$ (Corollary~\ref{mc:thm:rigidity}). Step 2: use the iteration in Section~\ref{mc:sec:iteration} (but without staying in a single transverse slice) to prove the rigidity theorem.

\textit{Summer 2026}: When completing Step 1, which itself also relies on a finite stopping-time version of the iteration from~\cite{CL}, the author realized that the iteration scheme can be done within individual slices and actually show that the singular set not only is non-isolated, but is also a $k$-dimensional graph, with natural $C^{1,\alpha}$-regularity from the spectral gap $(2,2+\gamma)$. Corollary~\ref{lr:cor:original} was also generalized to Theorem~\ref{lr:thm:main} since the only condition needed from assuming one tangent cone is local weak convergence to $\mfC$.

\textit{Since late September 2026}: This was when the author gained access to ChatGPT Pro. While the author already had all the core mathematical arguments at this point, ChatGPT made a major contribution in reorganizing the earlier proof into a more direct route to Theorem~\ref{lr:thm:main}. Most importantly, it proposed a useful Definition~\ref{mc:def:close}, which provides uniform closeness near the singular axis to start with. Since then, the writing process has involved intense conversation with ChatGPT, and Claude since November.

Interaction with AI serves two main purposes in this project: Make the exposition more readable and check the correctness. In particular, AI is used to create all visualizations, namely the figures and tables. The author welcomes feedback on the effectiveness of them. Much of the conversation with AI is dedicated to making the statements clean, while sufficiently accurate, and making the proofs convey intuition, while sufficiently rigorous. AI is also used in the literature review to make the references more comprehensive and precise.

\tableofcontents

\section{Setup}\label{sec:framework}
This section fixes notation, clarifies conventions, recalls the description of special Lagrangians near $\mfC$ by potentials due to Collins and Li~\cite{CL}, and defines the quantity which measures closeness to $\mfC$ in the rest of the paper. The reader familiar with~\cite{CL} may wish to read only Sections~\ref{sec:stable}, \ref{sec:error} and~\ref{sec:conventions}.

\subsection{Notation}
Put $n=k+m$, where $k\geq1$ and $m>2$. Write
\[
    (z,z')=(x+iy,\,x'+iy')\in\C^k\times\C^m = \C^n,
    \qquad r=|z'|,\qquad R=|(z,z')|,
\]
so that $z_j=x_j+iy_j$ for $1\leq j\leq k$ and $z'_l=x'_l+iy'_l$ for $1\leq l\leq m$. Unprimed letters $x=(x_1,\dots,x_k)$, $y=(y_1,\dots,y_k)$ always refer to the factor $\C^k$, and $x\cdot y$ is the inner product in $\R^k$.
The symbol $\rho$ will denote a positive scale, whereas $R$ denotes the ambient radial function. Let
\begin{equation*}
\begin{split}
    \text{Singular axis: } & S=\R^k\times\{0\}\\
    \text{Cylindrical cone: } & \mfC=S\times\bfC\\
    \text{Transverse cone: }  & \bfC=\Cone(\Sigma)\subset\C^m.
\end{split}
\end{equation*}
We assume that the link $\Sigma$ of $\bfC$ is smooth, compact, connected and embedded, that $\bfC$ is special Lagrangian of phase zero, and that $\bfC$ is nonflat and smooth away from its vertex. Thus $\sing\mfC=S$, justifying its name. The current associated to $\mfC$ always has multiplicity one.

We call $S$ the \emph{singular axis} of $\mfC$, and $GS$ the axis of a rotated cylinder $G\mfC$, $G\in SU(n)$. Let $T=S^\perp=i\R^k\times\C^m$ be the \emph{orthogonal complement} of $S$, with orthogonal projections $\pi_S$ and $\pi_T$. The standard symplectic form, holomorphic volume form and Liouville form are
\begin{gather*}
    \omega=\sum_{j=1}^k\dd x_j\wedge\dd y_j+\sum_{l=1}^m\dd x'_l\wedge\dd y'_l,
    \qquad \Omega=\dd z_1\wedge\cdots\wedge\dd z_k\wedge\dd z'_1\wedge\cdots\wedge\dd z'_m,\\
    \lambda =\iota_{X}\omega = \sum_{j=1}^k\bigl(x_j\dd y_j - y_j\dd x_j\bigr)+\sum_{l=1}^m\bigl(x'_l\dd y'_l - y'_l\dd x'_l\bigr),
\end{gather*}
so that $\dd\lambda=2\omega$. Here $X$ denotes the position vector. We write $J$ for the complex structure and $B^k_a$, $B^T_a$ for balls in $S$ and $T$.

A \emph{special Lagrangian current} $N$ in an open set $U$ is, as in the introduction, a locally integral current of multiplicity one, without boundary in $U$ and calibrated by $\operatorname{Re}\Omega$. It is area-minimizing, its underlying varifold is stationary, and its singular set $\sing N=\supp N\setminus N_{\reg}$ has Hausdorff dimension at most $n-2$~\cite{Almgren,DLSV}. As in~\cite{CL}, we write $\cH^n(N\cap A)$ for the volume of $N$ in an open set $A$, and all integrals over subsets of $N$ are with respect to the $n$-dimensional Hausdorff measure $\cH^n$. The \emph{volume density} of $N$ in the ball of radius $\rho$ centered at $p$,
\[
    \Theta_N(p,\rho)=\frac{\cH^n(N\cap B_\rho(p))}{\omega_n\rho^n},
\]
is nondecreasing in $\rho$ by the monotonicity formula, and $\Theta_N(p)=\lim_{\rho\downarrow0}\Theta_N(p,\rho)$ is the density of $N$ at $p$; we also write $\Theta_N(B_\rho(p))$ for $\Theta_N(p,\rho)$. The density of the model along its axis is
\begin{equation}\label{mc:eq:densitycone}
    \Theta_0=\Theta_{\mfC}(0)=\frac{\Vol(\Sigma)}{m\omega_m}>1.
\end{equation}

\emph{Weak convergence.} Suppose that special Lagrangian currents $N_i$ converge weakly, as currents in an open set $U$, to a special Lagrangian current $N$. Since they are all calibrated by $\operatorname{Re}\Omega$, we have $\int_{N_i}\phi=N_i(\phi\operatorname{Re}\Omega)\to\int_N\phi$ for every $\phi\in C_c(U)$. In particular, the measures $\cH^n\llcorner N_i$ converge weakly to $\cH^n\llcorner N$. Consequently the $N_i$ converge also as varifolds, their supports converge locally in the Hausdorff distance by monotonicity, and by Allard's regularity theorem~\cite{Allard} the convergence is smooth near every regular point of $N$; compare~\cite[Lemma~3.1]{CL}. We will use these facts freely. The convergence of the measures gives the following uniform bound for the density ratios.

\begin{lem}[Uniform volume density bound]\label{mc:lem:calibrated-convergence}
    Suppose $N_i$ is a sequence of special Lagrangian currents converging weakly to $\mfC$ on $B_2$, and let $\delta>0$. Then for all sufficiently large $i$,
    \[
        \Theta_{N_i}(B_t(p))\leq (1+\delta)\Theta_0
    \]
    for all $p\in B_1$, $0<t\leq1/2$.
\end{lem}
\begin{proof}
    Choose an auxiliary constant $\epsilon>0$ small enough and a finite set of points $P=\{p_1,\ldots,p_J\}\subset B_1$ dense enough that
    \begin{equation}\label{mc:eq:mass-net}
        \sup_{p\in B_1}\dist(p,P)<\epsilon\ll1.
    \end{equation}
    The closed balls $\overline B_{3/4}(p_j)$ are compact subsets of $B_2$. So weak convergence implies convergence of measures on these balls. In particular, for large enough $i$, for all $j\in\{1,\ldots,J\}$,
    \begin{equation}\label{mc:eq:mass-net-convergence}
        \cH^n(N_i\cap B_{3/4}(p_j))
        \leq \cH^n(\mfC\cap B_{3/4}(p_j))+\epsilon\,\omega_n\bigl(\tfrac34\bigr)^n\leq (1+\epsilon)\,\Theta_0\,\omega_n\bigl(\tfrac34\bigr)^n.
    \end{equation}
    Here we used $\cH^n(\mfC\cap B_\rho(q))\leq\Theta_0\,\omega_n\rho^n$ for every $q$, since the density of $\mfC$ is maximized when centering at the origin. Meanwhile, by \eqref{mc:eq:mass-net}, for any $p\in B_1$, $B_{3/4-\epsilon}(p)\subset B_{3/4}(p_j)$ for some $p_j\in P$, hence
    \begin{equation}\label{mc:eq:mass-ball-inclusion}
        \cH^n(N_i\cap B_{3/4-\epsilon}(p))
        \leq\cH^n(N_i\cap B_{3/4}(p_j)).
    \end{equation}
    Using monotonicity of volume densities centered at $p$, and combining with \eqref{mc:eq:mass-net-convergence} and \eqref{mc:eq:mass-ball-inclusion}, we obtain
    \[
        \Theta_{N_i}(B_t(p)) \leq \Theta_{N_i}(B_{3/4-\epsilon}(p))
        \leq(1+\epsilon)\Bigl(\frac{3/4}{3/4-\epsilon}\Bigr)^n\Theta_0
        \leq (1+\delta)\Theta_0
    \]
    for all $p\in B_1$, $0<t\leq 1/2$, as long as the auxiliary constant $\epsilon$ is chosen small enough.
\end{proof}

\subsection{Exact currents and their harmonic functions}\label{sec:exact}
Following~\cite[Definition~2.10]{CL}, a special Lagrangian current $N$ is \emph{exact} if there is a smooth function $\beta$ on $N_{\reg}$ with
\begin{equation}\label{mc:eq:primitive}
    \dd\beta=\tfrac12\lambda|_{N_{\reg}}.
\end{equation}
We call $\beta$ a Liouville potential on $N$. A priori, we do not assume that $\beta$ is bounded, or that $N_{\reg}$ is connected; so $\beta$ is determined up to a constant on each component of $N_{\reg}$. Exactness is invariant under dilations and rotations in $SU(n)$, and also under translations. For $a\in\C^n$, the Liouville potential for $N-a$ is 
\begin{equation}\label{mc:eq:centerprimitive}
    \beta_a(X)=\beta(X)-\tfrac12\omega(a,X).
\end{equation}
For $U\in SU(n)$, the Liouville potential for $\hat N = U^{-1}N$ is $\widehat\beta(X)=\beta(UX)$. Since $J$ exchanges the tangent and normal spaces of a Lagrangian plane,
\begin{equation}\label{mc:eq:gradientprimitive}
    |\nabla^N\beta|=\tfrac12|X^\perp|\leq\tfrac12|X|,\qquad
    |\nabla^Ny_j|=|(\partial_{x_j})^\perp|.
\end{equation}
Thus $\nabla\beta$ vanishes exactly when $N$ is a cone, and $\nabla y_j$ vanishes exactly when $N$ is invariant under translations in the direction $x_j$. It is a standard fact that $\beta$ and $y_j$ are harmonic on an exact special Lagrangian $N$.

\begin{lem}[Harmonic estimates]\label{mc:lem:meanvalue}
    Let $N$ be an exact special Lagrangian current in a neighborhood of $\overline B_4$, and assume that the Liouville potential $\beta$ is bounded on $N_{\reg}\cap B_4$. Then $\beta,y_1,\dots,y_k$ are harmonic, weakly (in the sense of varifolds) on $N$ and strongly on $N_{\reg}$. Consequently, they satisfy the following inequalities:
    \begin{equation}\label{mc:eq:meanvalue}
        \sup_{N_{\reg}\cap B_2}\beta^2\leq\frac1{\omega_n 2^n}\int_{N\cap B_4}\beta^2,\qquad
        \sup_{N_{\reg}\cap B_2}y_i^2\leq\frac1{\omega_n 2^n}\int_{N\cap B_4}y_i^2,
    \end{equation}
    \begin{equation}\label{mc:eq:energy}
        \int_{N\cap B_2}|\nabla \beta|^2\leq4\int_{N\cap B_3}\beta^2,\qquad
        \int_{N\cap B_2}|\nabla y_i|^2\leq4\int_{N\cap B_3}y_i^2.
    \end{equation}
\end{lem}

\begin{rk}
    The boundedness of $\beta$ is a hypothesis in this lemma, and it is used in the proof. We will verify it in Section~\ref{mc:sec:initial} when we apply the lemma to currents $N$ close to $\mfC$.
\end{rk}

\begin{proof}
    By~\cite[Lemma~2.12]{CL}, $\beta$ and $y_i$ are harmonic, weakly on $N$ and strongly on $N_{\reg}$. If $N$ were smooth, \eqref{mc:eq:meanvalue} would be the classical mean value inequality for the subharmonic functions $\beta^2$ and $y_i^2$ on a minimal submanifold~\cite[Corollary~1.17]{CMbook}, and \eqref{mc:eq:energy} would be the classical Caccioppoli inequality, i.e. reverse Poincar\'e inequality, for harmonic functions~\cite[Theorem~4.1]{GM}.

    In our case, $N$ is an area-minimizing integral current of multiplicity one~\cite{HL}, its underlying varifold is stationary~\cite[Lemma~33.2]{Simon}, and Almgren's regularity theorem~\cite{Almgren,DLSV} ensures that $\sing N$ has Hausdorff dimension at most $n-2$; in particular $\cH^{n-1}(\sing N)=0$. The cutoff argument of~\cite[Lemma~2.13]{CL}, recalled below, shows that for all $\zeta\in C^1_c(B_4)$,
    \begin{equation}\label{mc:eq:weak-identities}
        \int_N\langle\nabla\zeta,\nabla(\beta^2)\rangle=-2\int_N\zeta|\nabla \beta|^2, \qquad \int_N\langle\nabla\zeta,\nabla(y_i^2)\rangle=-2\int_N\zeta|\nabla y_i|^2.
    \end{equation}
    In particular $\beta^2$ and $y_i^2$ are weakly subharmonic on $N$ in the sense of varifolds.
    
    For \eqref{mc:eq:meanvalue}, we apply the mean value inequality~\cite[Proposition~3.8]{CMbook} for weakly subharmonic functions on stationary varifolds. For $a\in N_{\reg}\cap B_2$ the ball $B_2(a)$ lies in $B_4$ and $\Theta_N(a)=1$, hence
    \[
        u(a)^2\leq\frac1{\omega_n2^n}\int_{N\cap B_2(a)}u^2\leq\frac1{\omega_n2^n}\int_{N\cap B_4}u^2,
    \]
    which is \eqref{mc:eq:meanvalue}. For \eqref{mc:eq:energy} we follow the standard proof of the Caccioppoli inequality. Let $\phi=1$ in $B_2$, $\phi=0$ outside $B_3$, and $\phi=3-R$ in $B_3\setminus B_2$, and take $\zeta=\phi^2$ in \eqref{mc:eq:weak-identities} (by approximation, since $\phi$ is only Lipschitz). Then the Cauchy--Schwarz inequality for $\phi\nabla\beta$ and $2\beta\nabla\phi$ gives
    \[
        2\int_N\phi^2|\nabla \beta|^2 \overset{\eqref{mc:eq:weak-identities}}{=} -4\int_N\phi \beta\langle\nabla\phi,\nabla \beta\rangle \overset{\text{C-S}}{\leq}\int_N\phi^2|\nabla \beta|^2+4\int_N\beta^2|\nabla\phi|^2,
    \]
    and $|\nabla\phi|\leq1$ gives \eqref{mc:eq:energy}.

    In short, the argument in~\cite[Lemma~2.13]{CL} can be summarized as the following:
    \begin{enumerate}
        \item Construct the $\epsilon$-neighborhood $U_\epsilon$ of $\sing N$. Since $\sing N$ has dimension at most $n-2$, $U_\epsilon$ is the union of $\lesssim \epsilon^{2-n}$ balls of radius $\epsilon$, so $\cH^n(U_\epsilon\cap N) \lesssim \epsilon^{2-n}\cdot \epsilon^{n} \sim \epsilon^{2}$ (the actual construction is slightly more complicated: we assumed Minkowski dimension $n-2$ here while the actual condition is Hausdorff dimension $n-2$)
        \item Construct a cutoff function $\eta$ supported away from $U_\epsilon$, with $\eta = 1$ outside $U_{2\epsilon}$, and $|\nabla \eta|\sim \epsilon^{-1}$ supported on $U_{2\epsilon}\setminus U_\epsilon$.
        \item Besides $|\nabla \eta|$, all relevant quantities are bounded: $\beta$ by assumption, $|\nabla\beta|\leq\frac12|X|\leq 2$, $|y_i|\leq|X|\leq 4$, and $|\nabla y_i|\leq 1$.
    \end{enumerate}
    Finally, for $\zeta\geq0$, using integration by parts and the strong subharmonicity of $\beta^2$ on $N_{\reg}$,
    \begin{equation*}
    \begin{split}
        \int_N\langle\nabla\zeta,\nabla(\beta^2)\rangle &= \int_{N_{\reg}}\eta\langle\nabla\zeta,\nabla(\beta^2)\rangle + \int_N(1-\eta)\langle\nabla\zeta,\nabla(\beta^2)\rangle\\
        &=-\int_{N_{\reg}}\eta\zeta\,\Delta(\beta^2) - \int_{N_{\reg}}\zeta\langle\nabla\eta,\nabla(\beta^2)\rangle + \int_N(1-\eta)\langle\nabla\zeta,\nabla(\beta^2)\rangle.
    \end{split}
    \end{equation*}
    The first integral is non-positive; the second integrand is supported on $(U_{2\epsilon}\setminus U_\epsilon)\cap N$ and of order $\epsilon^{-1}$, so the second integral is of order $\lesssim \epsilon^{2}\cdot \epsilon^{-1}\sim \epsilon$; the third integrand is supported on $U_{2\epsilon}\cap N$ and bounded, so the third integral is of order $\lesssim\epsilon^2$. Since $\epsilon$ can be arbitrarily small, $\beta^2$ is weakly subharmonic. Keeping the first integral, which equals $-2\int\eta\zeta|\nabla\beta|^2$, gives the first identity in \eqref{mc:eq:weak-identities}, and the same argument applied to the vector field $\nabla y_i^2$ gives the second.
\end{proof}

\subsection{Stable cones}\label{sec:stable}
We use $\Delta=\operatorname{div}\nabla$. By separation of variables, $r^\mu\phi(\sigma)$ is harmonic on $\bfC$ if and only if $-\Delta_\Sigma\phi=\mu(\mu+m-2)\phi$. Let $\cH_\mu(\bfC)$ be the space of homogeneous harmonic functions of degree $\mu$ on $\bfC$. Recall from the introduction that $\bfC$ is stable if the only homogeneous harmonic functions on $\bfC$ with degree in $(0,2]$ are those generated by translations and rotations, that is,
\begin{equation}\label{mc:eq:stable-quadratics}
\begin{gathered}
    \cH_\mu(\bfC)=0\quad\text{for }\mu\in(0,2)\setminus\{1\},
    \qquad
    \cH_1(\bfC)=\bigl\{\omega(a,z')|_{\bfC}:a\in\C^m\bigr\},\\
    \cH_2(\bfC)=\bigl\{\tfrac12\omega(Az',z')|_{\bfC}:A\in\mathfrak{su}(m)\bigr\}.
\end{gathered}
\end{equation}
The functions in $\cH_1(\bfC)$ are the potentials of the translations of $\bfC$, and those in $\cH_2(\bfC)$ are the potentials of the rotations. $\Delta_\Sigma$ has discrete spectrum, so there is a gap $(2,2+\gamma)$ above degree two:
\begin{equation}\label{eq:gap}
    \cH_\mu(\bfC)=0\quad\text{for }2<\mu<2+\gamma,\qquad\text{for some }\gamma=\gamma(\Sigma)\in(0,1].
\end{equation}
In the terminology of~\cite{CL}, a stable cone is rigid~\cite[Definition~2.4]{CL} and integrable~\cite[Definition~2.2]{CL}; compared to their rigidity, our stability requires in addition that there are no harmonic functions of non-integer degree below two.

\emph{Stable cylinders.} For $a\in\C^n$ and $A\in\mathfrak{su}(n)$ let
\begin{align}
    \ell_a(X)&=\omega(a,X)|_{\mfC},\label{mc:eq:translation-mode}\\
    q_A(X)&=\tfrac12\omega(AX,X)|_{\mfC}.\label{mc:eq:rotation-mode}
\end{align}
These are harmonic functions on $\mfC$, homogeneous of degrees one and two. They are the potentials of $\mfC+ta$ and $\exp(tA)\mfC$ as graphs over $\mfC$ to first order in $t$; see Lemma~\ref{mc:lem:chart-refit}. Let $\cH_d(\mfC)$ be the space of homogeneous harmonic functions of degree $d$ in $W^{1,2}((\mfC\setminus S)\cap B_1)$ i.e. with finite Dirichlet energy in $(\mfC\setminus S)\cap B_1$. The next lemma is the counterpart of stability for the cylinder: if the cross-section $\bfC$ is stable, then the constants and the functions \eqref{mc:eq:translation-mode}--\eqref{mc:eq:rotation-mode} exhaust $\cH_d(\mfC)$ for $d\leq2$, and there is a gap above degree two.

\begin{lem}[Stable cylinders]\label{mc:lem:stable-cylinder}
    Let $\bfC$ be stable. If $d<2+\gamma$ and $\cH_d(\mfC)\neq0$, then $d\in\{0,1,2\}$. Moreover, 1) $\cH_0(\mfC)$ consists of the constants; 2) $a\mapsto\ell_a$ is an isomorphism from $S^\perp$ onto $\cH_1(\mfC)$; and 3) $A\mapsto q_A$ maps $\mathfrak{su}(n)$ onto $\cH_2(\mfC)$, with kernel the Lie algebra $\mathfrak h$ of the stabilizer $H=\{G\in SU(n):G\mfC=\mfC\}$.
\end{lem}
\begin{proof}
    \emph{The form of $\cH_d(\mfC)$.} Every $h\in\cH_d(\mfC),d\geq 0$ is a finite sum
    \begin{equation}\label{mc:eq:degrees}
        h=\sum_{\mu_j+i+2l=d}Y_i(x)\,r^{\mu_j}\phi_j(\sigma)\,P_{i,j,l}\bigl(|x|^2,r^2\bigr),\qquad i,l\in\Z_{\geq0},
    \end{equation}
    where $Y_i$ is a homogeneous harmonic polynomial on $\R^k$ of degree $i\geq 0$, $r^{\mu_j}\phi_j(\sigma)$ is a homogeneous harmonic function on $\bfC$ of degree $\mu_j\geq0$; and $P_{i,j,l}$ is a homogeneous polynomial of degree $l$. This follows from the separation of variables used in~\cite[Proposition~4.5]{CL}, compare~\cite[Appendix~1]{Simon94}.

    \emph{Possible degrees.} By stability and the connectedness of $\Sigma$, the possible values of $\mu_j$ are $0,1,2$ and numbers at least $2+\gamma$. Hence the only possible degrees not exceeding $2$ are $0$, $1$ and $2$. We now enumerate by possible values of $(\mu_j,i,l)$ for $d=\mu_j + i + 2l = 0,1,2$.
    
    \emph{Degree $d=0$.} $(\mu_j,i,l)=(0,0,0)$: constants.

    \emph{Degree $d=1$.} There are two kinds of terms. $(\mu_j,i,l)=(0,1,0)$: linear functions of $x$, which correspond $1$-to-$1$ to translations in direction of $i\R^k$ within $\C^k$; $(\mu_j,i,l)=(1,0,0)$: the elements of $\cH_1(\bfC)$, which, by stability, correspond $1$-to-$1$ to translations of $\bfC$ within $\C^m$. Together, $a\mapsto\ell_a$ is an isomorphism from $S^\perp=i\R^k\times\C^m$ onto $\cH_1(\mfC)$.

    \emph{Degree $d=2$.} There are four kinds of terms. $(\mu_j,i,l)=(2,0,0)$: the elements of $\cH_2(\bfC)$; $(\mu_j,i,l)=(1,1,0)$: the products $x_j\phi(z')$ with $\phi\in\cH_1(\bfC)$; $(\mu_j,i,l)=(0,2,0)$: the traceless quadratic forms $x^{\mathsf T}Mx$, $\tr M=0$; $(\mu_j,i,l)=(0,0,1)$: the multiples of $|x|^2-\frac km r^2$. The last two kinds together are the functions
    \begin{equation}\label{mc:eq:trace-balance}
        H_M(x,z')=x^{\mathsf T}Mx-\frac{\tr M}{m}r^2,
        \qquad M\in\operatorname{Sym}_k(\R).
    \end{equation}
    By stability, the first kind are of the form $q_A$ with $A\in\mathfrak{su}(m)$. By stability, the second kind are the products $\ell_a\ell_{a'}$ of the translation potentials of the two factors, with $a\in i\R^k$ and $a'\in\C^m$. Set
    \[
        A_B=\begin{pmatrix}0&B\\-B^*&0\end{pmatrix}\in\mathfrak{su}(n),\qquad B=-i\,a\,a'^*\in\C^{k\times m},
    \]
    then $\ell_a\ell_{a'}=q_{A_B}$. For the functions $H_M$,
    \begin{equation}\label{mc:eq:AS}
        A_M=\operatorname{diag}\left(-2iM,\;\frac{2i\tr M}{m}I_m\right)\in\mathfrak{su}(n),
        \qquad q_{A_M}=H_M.
    \end{equation}
    Hence $A\mapsto q_A$ maps $\mathfrak{su}(n)$ onto $\cH_2(\mfC)$. Moreover, $A$ is in the kernel if and only if the rotation it induces preserves $\mfC$, i.e. $\exp(tA)\mfC=\mfC$ for all $t$ and $A\in\mathfrak h$.
    
\end{proof}

Table~\ref{mc:tab:low-modes} summarizes the proof, and refines Table~\ref{tab:intro-modes} by splitting each degree according to the two factors. Each mode of degree at most two on $\mfC$ is the potential of a translation or a rotation, as on each factor. The products of the translation potentials of the two factors are the potentials of the rotations which mix $\C^k$ and $\C^m$. The only mode which is not a product is the potential of $A_I$, which rotates $\C^k$ and $\C^m$ by opposite phases, $e^{-2i\theta}$ and $e^{2ik\theta/m}$, balanced so that $A_I\in\mathfrak{su}(n)$.

\begin{table}[ht]
    \centering
    \small
    \begin{tabular}{@{}cllll@{}}
        \toprule
        $d$ & $(\mu_j,i,l)$ & mode on $\mfC$ & generator & geometric meaning\\\midrule
        $0$ & $(0,0,0)$ & constants & & normalization of $\beta$ and $f$\\\addlinespace
        $1$ & $(0,1,0)$ & $x_j$ & $\ell_a$, $a\in i\R^k$ & translation of the $\R^k$ factor within $\C^k$\\
            & $(1,0,0)$ & $\cH_1(\bfC)$ & $\ell_a$, $a\in\C^m$ & translation of $\bfC$\\\addlinespace
        $2$ & $(2,0,0)$ & $\cH_2(\bfC)$ & $q_A$, $A\in\mathfrak{su}(m)$ & rotation of $\bfC$\\
            & $(1,1,0)$ & $x_j\phi$, $\phi\in\cH_1(\bfC)$ & $q_{A_B}$ & rotation mixing $\C^k$ and $\C^m$\\
            & $(0,2,0)$ & $x^{\mathsf T}Mx$, $\tr M=0$ & $q_{A_M}$ & rotation of the $\R^k$ factor within $\C^k$\\
            & $(0,0,1)$ & $|x|^2-\frac km r^2$ & $q_{A_I}$ & opposite phase rotations of $\C^k$ and $\C^m$\\
        \bottomrule
    \end{tabular}
    \caption{The homogeneous harmonic functions of degree at most two on a stable cylinder $\mfC$ (Lemma~\ref{mc:lem:stable-cylinder}).
    }
    \label{mc:tab:low-modes}
\end{table}

\subsection{Graphs over the cylinder}\label{sec:graphs}
We recall from~\cite[Section~2.3]{CL} how special Lagrangians near $\mfC$ are described by potentials. Cover $\Sigma$ by finitely many open sets $U_\alpha\subset S^{2m-1}$ such that each $\C^k\times\Cone(U_\alpha)$ carries \emph{adapted Darboux coordinates}: symplectic coordinates in which $\mfC$ is the zero section, and which are compatible with dilations. In such a chart, a Lagrangian which is $C^1$-close to $\mfC$ is the graph of the differential of a function $f_\alpha$ on $\Cone(U_\alpha)\subset \mfC$. As in~\cite[Lemma~3.1]{CL}, we say that $N$ is \emph{graphical} over a region $\mfC\cap B_\rho\cap\{r>t\}$ if $N\cap B_\rho\cap\{r>t\}$ is, in each chart, the graph of $\dd f_\alpha$ for a function $f_\alpha$ defined on $\mfC\cap B_\rho\cap\{r>t\}$. Note that this is a statement about \emph{all} of $N$ in $B_\rho\cap\{r>t\}$. If $N$ is special Lagrangian, $f_\alpha$ satisfies
\[
    \Delta_{\mfC}f_\alpha=Q(\dd f_\alpha,D^2f_\alpha),\qquad Q=O(|\dd f_\alpha|^2+|D^2f_\alpha|^2),
\]
and if $N$ is exact with Liouville potential $\beta$, then on the graph
\begin{equation}\label{mc:eq:CLidentities}
    y_j=-\partial_{x_j}f_\alpha,
    \qquad
    \beta=f_\alpha-\tfrac12 R\,\partial_Rf_\alpha+c_\alpha = \tfrac12 R^3\bigl(R^{-2}f_\alpha\bigr)+c_\alpha
    =:\cB f_\alpha+c_\alpha.
\end{equation}
The gradient of $f_\alpha$ is determined by $N$, and once the additive constant of $\beta$ is fixed, we fix the additive constant of each $f_\alpha$ by requiring $c_\alpha=0$. Since the link $\Sigma$ is connected, so is $\mfC\cap B_\rho\cap\{r>t\}$ and hence the graphical part of $N$, so $\beta$ is normalized by a single additive constant there, and this normalization is consistent across the charts. Potentials normalized in this way are determined by $N$ and $\beta$. Replacing $\beta$ by $\beta-c$ simultaneously replaces each $f_\alpha$ by $f_\alpha-c$. On the overlap of two charts, they agree to second order~\cite[Lemma~2.20]{CL}: if $r^{-1}|\dd f_\alpha|+|D^2f_\alpha|\leq\epsilon$ for a small $\epsilon$, then
\begin{equation}\label{eq:overlap}
    r^{-2}|f_\alpha-f_{\alpha'}|\leq C\epsilon^2.
\end{equation}
As in~\cite{CL} we write $f=(f_\alpha)$, and a norm of $f$ is the maximum of the norms of the $f_\alpha$.

The potentials are solutions to the special Lagrangian graph equation on $\mfC$ with small slope, thus satisfy the usual interior estimates.

\begin{lem}[Interior estimates]\label{lem:interior}
    Let $K'\Subset K$ be relatively compact open subsets of $\mfC\setminus S$ and $j\geq0$. There are constants $\eta>0$ and $C$, depending on $K$, $K'$ and $j$, such that if a special Lagrangian $N$ is graphical over $K$ with $r^{-1}|\dd f|+|D^2f|\leq\eta$, then
    \[
        \norm{f}_{C^j(K')}\leq C\norm{f}_{L^2(K)}.
    \]
\end{lem}

For $j=1,2$, this is proved as in~\cite[Lemma~3.3]{CL}. The higher derivatives are estimated by differentiating the equation and applying standard Schauder estimates.

\subsection{The error and admissible currents}\label{sec:error}
Fix the graphical cutoff constant $\tau=1/10$. Following~\cite[(3.4)]{CL}, we define for $c\in\R$
\begin{align}
    F_c(N,\rho)^2
    &=(2\rho)^{-n-4}
    \norm{f-c}_{L^2(\mfC\cap B_{2\rho}\cap\{r>2\tau\rho\})}^2,\label{mc:eq:F}\\
    B_c(N,\rho)^2
    &=(4\rho)^{-n-4}\int_{N\cap B_{4\rho}}(\beta-c)^2,\label{mc:eq:B}\\
    Y(N,\rho)^2
    &=(4\rho)^{-n-2}\int_{N\cap B_{4\rho}}|y|^2,\label{mc:eq:Y}
\end{align}
and define the \emph{error} of $N$ at scale $\rho$,
\begin{equation}\label{mc:eq:error}
    \cE(N,\rho)
    =\inf_{c\in\R}\left(F_c(N,\rho)^2+B_c(N,\rho)^2+Y(N,\rho)^2\right)^{1/2}.
\end{equation}
The powers of $\rho$ are chosen so that the error is scale-invariant, i.e. $\cE(N,\rho)=\cE(\rho^{-1}N,1)$: potentials and Liouville potentials scale quadratically, and $y$ linearly. The infimum over $c$ removes the freedom in the choice of the Liouville potential. We always normalize $\beta$, and therefore also $f$, so that the minimum is attained at $c=0$. We then write $F$, $B$, $Y$ for $c=0$. The minimizing constant has no geometric meaning, and to bound $\cE$ from above we may use any constant.

\emph{Geometric meaning of the error.} Intuitively, the three terms measure different features of $N$.
\begin{itemize}
    \item By \eqref{mc:eq:energy}, $B$ controls $|\nabla\beta|=\tfrac12|X^\perp|$, where $X^\perp$ is the normal part of the position vector. Thus $B$ tests how cone-like $N$ is, globally, including near the axis. However, it does not see which cone $N$ is close to.
    \item By Lemma~\ref{lem:interior}, $F$ controls $\nabla f$ and its derivatives, so it measures the distance and tilt from $N$ to the particular cone $\mfC$, but only away from the axis, where $N$ is a graph over $\mfC$.
    \item The functions $y_j$ vanish on the subspace $\{y_i=0, i=1,\cdots,k\}=\R^k\times\C^m$ which includes $\mfC$; $Y$ measures how far $N$ is displaced from this subspace. Moreover, \eqref{mc:eq:energy} implies $Y$ controls $\nabla y_i$, the tilt of $N$ out of the direction of $S$. In other words, $Y$ measures how close $N$ is to splitting off the directions of $S$, globally, including near the axis.
\end{itemize}

Let $\eta_*>0$ be a small constant depending only on $\Sigma$ and $k$, smaller than the thresholds $\eta_3$ of Proposition~\ref{prop:CL} below and $\eta$ of Lemma~\ref{lem:interior} for the finitely many regions to which that lemma is applied.

\begin{defn}\label{mc:def:admissible}
    A current $N$ is \emph{admissible} if
    \begin{enumerate}
        \item $N$ is an exact special Lagrangian current in a neighborhood of $\overline B_4$;
        \item its Liouville potential $\beta$ is bounded on $N_{\reg}\cap B_4$;
        \item $N$ is graphical over $\mfC\cap B_2\cap\{r>2\tau\}$, with
            \begin{equation}\label{mc:eq:slope}
                \sup\bigl(r^{-1}|\dd f|+|D^2f|\bigr)\leq\eta_*;
            \end{equation}
        \item $\cE(N,1)\leq1$.
    \end{enumerate}
    We say that $N$ is admissible with error $e$ if $e=\cE(N,1)$, and admissible at scale $\rho$ if $\rho^{-1}N$ is admissible.
\end{defn}

No volume bound for $N$ or pointwise bound for $\beta$ and $y$ are assumed. The following lemma shows that they are consequences of admissibility.

\begin{lem}[Estimates for admissible currents]\label{mc:lem:local-mass}
    There is a constant $C$, depending only on $\Sigma$ and $k$, such that every admissible current $N$ with error $e$, normalized by a minimizing constant, satisfies:
    \begin{enumerate}
        \item[\textup{(a)}] $\displaystyle\sup_{N_{\reg}\cap B_2}(|\beta|+|y|)\leq Ce$ and $\displaystyle\int_{N\cap B_2}\bigl(|\nabla\beta|^2+|\nabla y|^2\bigr)\leq Ce^2$;
        \item[\textup{(b)}] $\cH^n(N\cap B_{3/2})\leq C$.
    \end{enumerate}
\end{lem}
\begin{proof}
    By conditions (1) and (2) of Definition~\ref{mc:def:admissible}, Lemma~\ref{mc:lem:meanvalue} applies to $N$. Since $\beta$ is normalized by a minimizing constant, $B(N,1)\leq e$ and $Y(N,1)\leq e$, so (a) follows from \eqref{mc:eq:meanvalue}, \eqref{mc:eq:energy} and the definitions \eqref{mc:eq:B}--\eqref{mc:eq:Y}. Part (b) is proved in Appendix~\ref{app:mass}.
\end{proof}

The idea behind the proof of (b) is as follows. Consider the vector field $V=(0,z')$ which generates transverse dilations $(x,y,z')\mapsto(x,y,\lambda z')$, which leave $\mfC$ invariant. The error $e$ controls how far $N$ is from being invariant under them.
Thus by the first variation formula and \eqref{mc:eq:transverse-div} (a cylindrical version of the monotonicity formula), the volume of $N$ in a tube near the axis is, up to a small error, controlled by the flux of $V$ through a transverse annulus $\{1/4\leq r\leq1/2\}$ around the tube, which is bounded because this annulus lies in the graphical region. The volume in the graphical region is also bounded, so the total volume of $N$ is bounded.

In the application of our main result, admissible currents arise from a current weakly close to $\mfC$. For those, (b) and (P2) (needed below in Proposition~\ref{mc:prop:propagation}) follow directly from Lemma~\ref{mc:lem:calibrated-convergence}. We nevertheless state (b) for all admissible currents, so that the quantitative closeness notions of admissibility and $\varepsilon$-closeness (Definition~\ref{mc:def:close}) do not have to include volume conditions in their definitions. In comparison, (P2) and volume-excess controls are essential components in every step of the iteration scheme of~\cite{CL}.

\subsection{Propagation of graphicality}
We now state a main quantitative output we take from~\cite{CL} in our own notation: if $N$ is a small graph over $\mfC$ outside a tube, and $B$ and $Y$ are small, then the graph extends inwards, up to a thinner tube with radius controlled by $B$ and $Y$.

\begin{prop}[Quantitative graphical propagation, {\cite[Proposition~3.5]{CL}}]\label{prop:CL}
    There are constants $\eta_3,\delta_1,\delta_2>0$ and $C$, depending only on $\Sigma$ and $k$, with the following property. Let $\rho>0$ and let $N$ be an exact special Lagrangian current such that
    \begin{enumerate}
        \item[\textup{(P1)}] ($C^1$-bound on the graph, and $L^2$-bound on the potential) $N$ is graphical over $\mfC\cap B_{2\rho}\cap\{r>2\tau\rho\}$, with normalized potential $f$ satisfying $r^{-1}|\dd f|+|D^2f|\leq\eta_3$ and $F:=F(N,\rho)\leq\delta_1$;
        \item[\textup{(P2)}] (Uniform volume density bound) for every $p\in S\cap B_{2\rho}$,
            \[
                \cH^n(N\cap B_{2\rho}(p))\leq\cH^n(\mfC\cap B_{2\rho}(p))+\omega_n(\rho/6)^n;
            \]
        \item[\textup{(P3)}] ($L^2$-bound on the harmonic functions) $B+Y:=B(N,\rho)+Y(N,\rho)\leq\delta_2$.
    \end{enumerate}
    Then there is $\tau_*$ with $\tau_*^2\leq C\bigl(B+Y\bigr)$ such that $N$ is graphical over $\mfC\cap B_{3\rho/2}\cap\{r>\tau_*\rho\}$, and there
    \[
        r^{-2}|f|+r^{-1}|\dd f|+|D^2f|\leq C\left(\Bigl(\frac r\rho\Bigr)^{-2}\bigl(B+Y\bigr)+F\right).
    \]
\end{prop}

This is~\cite[Proposition~3.5]{CL} with their parameter $\gamma=5/6$; (P1)--(P3) are the small graph property, the volume property, and the harmonic property of~\cite[Definition~3.4]{CL}. Roughly, the proof goes like this. We want to propagate the smallness of the scale-invariant potential $r^{-2}f$ inward in the transverse radial direction $\partial_r$ and we already know its total radial derivative along $\partial_R$ and axial derivative $\partial_x$ are given by $\beta$ and $y$ respectively by \eqref{mc:eq:CLidentities}. Thus we may express $\partial_r\bigl(r^{-2}f\bigr)$ using the orthogonal decomposition $R\partial_R = X\cdot \nabla = x\cdot\nabla_x + r\partial_r$,
\begin{equation}\label{mc:eq:radial-transfer}
\begin{split}
    \partial_r\bigl(r^{-2}f\bigr) &= -2r^{-3}f + r^{-2}\partial_r f = r^{-3}(-2f + r\partial_r f)\\
    &= r^{-3}(-2f + R\partial_R f - x\cdot \nabla_x f) \overset{\eqref{mc:eq:CLidentities}}{=} r^{-3}\bigl(-2\beta+x\cdot y\bigr).
\end{split}
\end{equation}
Hence bounds for $\beta$ and $y$ can be integrated inwards along rays to bound $r^{-2}f$ as long as the graph exists; and the graph continues to exist as long as $r^{-2}f$ (thus the $C^1$-norm of the graph by Lemma~\ref{lem:interior}) is small, by Allard regularity. The volume bound (P2) is needed for the Allard regularity step~\cite[Proposition~3.2]{CL}. It guarantees that no other disconnected piece of $N$ is present.

\subsection{Conventions}\label{sec:conventions} This section is a rather comprehensive bookkeeping that is meant to make it easier for you (with your AI) to digest the notations and logical dependencies of this paper.

\emph{Scaling.} Our statements are scale-invariant and are usually formulated at unit scale. To apply such a statement at a center $a$, at scale $\ell>0$ and in a frame rotated by $G\in SU(n)$, one applies it to
\begin{equation}\label{conv:eq:rescale}
    \widetilde N=\ell^{-1}G^{-1}(N-a).
\end{equation}

\emph{Constants.} Unless stated otherwise, $C$ and $c$ denote positive constants which depend only on $\Sigma$ and $k$ and may change from line to line; further dependence is indicated by subscripts. The order in which the main constants are chosen is: first $\Sigma$ and $k$, which determine the spectral gap $\gamma$; then the contraction scale $\vartheta$ of Proposition~\ref{mc:prop:improvement}; then the smallness thresholds for the error; and finally the accuracy $\eta$, which is controlled by a power of the error.

\emph{Thresholds and normalizations.} The smallness thresholds for the error are, in the order in which they are chosen, $\epsilon_1$ (Proposition~\ref{mc:prop:propagation}), $\epsilon_*$ (Proposition~\ref{mc:prop:improvement}), $\epsilon_{\mathrm c}\leq\min\{\epsilon_*,\epsilon_1\}$ (Proposition~\ref{mc:prop:center}), and $\varepsilon_{\mathrm u}\leq\epsilon_{\mathrm c}$ (Theorem~\ref{mc:cor:uniform-output}); all depend only on $\Sigma$ and $k$. Besides $\rho_*$, $\sigma_0$ and $\alpha$ from the table below, the constants in Theorem~\ref{mc:cor:uniform-output} are $C$, $\varepsilon_{\mathrm u}$, $r_*$, $b$ and $\delta_H$. The Liouville potential $\beta$ is determined up to additive constants (Section~\ref{sec:exact}), and it fixes the potential through $c_\alpha=0$ (Section~\ref{sec:graphs}). The error does not depend on this constant; statements about $\beta$ itself, such as Lemma~\ref{mc:lem:local-mass} and Proposition~\ref{mc:prop:propagation}, use the normalization by a minimizing constant (Section~\ref{sec:error}), and other normalizations occur only inside proofs. For small slope, a graph in the sense of Section~\ref{sec:graphs} is a normal graph over $\mfC_{\reg}$ with comparable scale-invariant norms, and conversely; we use the two descriptions interchangeably.

\emph{Notation.} The main symbols are collected below.
\begin{center}
    \begin{tabular}{@{}ll@{}}
        \toprule
        $r=|z'|$, $R=|X|$ & distance to $\C^k\times\{0\}$, distance to the origin\\
        $S$, $T=S^\perp$, $u+T$ & axis of $\mfC$, its orthogonal complement, transverse slices\\
        $\cH^n(N\cap A)$, $\Theta_N(p,\rho)$ & volume of $N$ in $A$; density ratio\\
        $\beta$, $y=(y_1,\dots,y_k)$ & Liouville potential of $\lambda$ on $N$; imaginary parts of the first $k$ coords.\\
        $f$, $\cB f=f-\frac12R\,\partial_Rf$ & potential of $N$ over $\mfC$; the operator relating it to $\beta$\\
        $\cE(N,\rho)$, $e$ & error of $N$ at scale $\rho$; error of an admissible current\\
        $\ell_a$, $q_A$ & potentials of translations and rotations, \eqref{mc:eq:translation-mode}--\eqref{mc:eq:rotation-mode}\\
        $\tau=\frac1{10}$, $\rho_0=\frac3{16}$, $\rho_*=\frac1{100}$ & graphical cutoff; radius of the extended graph; initial scale\\
        $\gamma$, $q=\frac14$, $\vartheta$ & spectral gap; contraction of the error; contraction of the scale\\
        $\sigma_0=\log q/\log\vartheta$, $\alpha=\sigma_0/2$ & decay exponent of the error; H\"older exponent\\
        $p(u)$, $D_u=G_u\mfC$, $S_u=G_uS$ & singular point in $u+T$; its tangent cone; the axis of the cone\\
        \bottomrule
    \end{tabular}
\end{center}

\section{Weak closeness and small error}\label{mc:sec:initial}

This section proves the equivalence of weak convergence to $\mfC$ and the convergence of admissible error to zero for a sequence of exact special Lagrangian currents, in the sense that convergence in one sense at one scale implies convergence in the other sense at a smaller scale. This allows us to initialize the quantitative iteration scheme. This consequence is already used in the proof of~\cite[Theorem~1.1]{CL}, as a direct corollary of Allard's regularity theorem. We decide to spell out the proof to make the reason why $\norm{\beta}_{L^2}$ does not concentrate more explicit.

Section~\ref{mc:sec:weak-to-error} proves the implication we need most: if exact special Lagrangian currents converge weakly to $\mfC$, then after restricting to a smaller ball they are admissible and their errors tend to zero (Proposition~\ref{mc:lem:init}). It ends with the converse (Proposition~\ref{mc:prop:converse}), proved in Appendix~\ref{app:mass}, which implies the equivalence of the two notions of convergence (Remark~\ref{mc:rk:equivalence}). Section~\ref{mc:sec:small-error} collects quantitative estimates about an admissible current with small error needed in later sections. Section~\ref{mc:sec:axis} introduces a definition that records this closeness at every point of the axis at once (Definition~\ref{mc:def:close}), which is only used in the proof of Theorem~\ref{mc:cor:uniform-output} (the main result).

\subsection{From weak closeness to small error}\label{mc:sec:weak-to-error}
Suppose $N_i\to\mfC$ weakly. Allard regularity gives smooth convergence away from $S$, so $df_i$ tend to zero there. The potentials $f_i$, suitably normalized, also tend to $0$. $y$ is small in $L^2$ simply because it vanishes on $\mfC$. The last part of the error, however, is the $L^2$ norm of $\beta_i$ over all of $N_i\cap B_4$, including the part inside a tube around $S$ where there is no graphicality. Note that $\beta$ is only defined up to a constant on each component of the regular set, and a priori it could be unbounded on pieces of $N_{i,\reg}$ lying inside the tube disconnected from the graphical region. To prove the non-concentration of the $L^2$ norm of $\beta$, three facts help.
\begin{enumerate}
    \item On the graphical region, Allard regularity also implies smallness of $\beta$.
    \item $|\nabla\beta|\leq\frac12|X|$ is bounded, so $\beta$ cannot change much along a short path.
    \item Every regular point in the tube can be joined to the graphical region by a path of length $O(t)$ within the regular set, where $t$ is the radius of the tube. This follows by comparing volume growth: inside the tube, intrinsic balls of the Lagrangian $N$ would grow exponentially, while extrinsic balls have bounded density (Lemma~\ref{mc:lem:exit}).
\end{enumerate}

Fact (3) provides a Poincar\'e type inequality: it bounds $\beta$ in terms of $\nabla\beta$. Similar intrinsic-ball arguments have been used by Neves~\cite[Lemma~3.9]{NevesSurvey} and Li~\cite[\S5.2.1]{LiTY}.

\emph{Intrinsic balls.} Let $N$ be a special Lagrangian current in an open set $U$. For $p,X\in N_{\reg}$, let $d_p(X)$ be the infimum of the lengths of paths in $N_{\reg}$ from $p$ to $X$, with $d_p(X)=\infty$ if $X$ lies in another component of $N_{\reg}$. The function $d_p$ is $1$-Lipschitz on $N_{\reg}$. Let $I_s(p)=\{d_p<s\}$ be the intrinsic ball of radius $s$, and write $A(s)=\cH^n(I_s(p))$. Since $|X-p|\leq d_p(X)$, we have $I_s(p)\subset B_s(p)$, i.e. for fixed center and radius, the intrinsic ball is contained in the extrinsic ball. The following lemma bounds the volume growth of intrinsic balls from below.

\begin{lem}[Volume growth of intrinsic balls]\label{mc:lem:intrinsic-growth}
    Let $N$ be a special Lagrangian current in an open set $U$, let $p\in N_{\reg}$, and let $\bar s>0$ with $\overline B_{\bar s}(p)\subset U$.
    \begin{enumerate}
        \item[\textup{(a)}] $A(s)\geq\omega_ns^n$ for $0<s\leq\bar s$.
        \item[\textup{(b)}] If $I_{\bar s}(p)\subset\{r\leq t\}$ for some $t>0$, then $A(s_1)\geq e^{m(s_1-s_0)/t}A(s_0)$ for $0<s_0<s_1\leq\bar s$.
    \end{enumerate}
\end{lem}

\begin{proof}
    We use the following flux inequality for minimal currents, Lemma~\ref{mc:lem:flux} (see proof in Appendix~\ref{app:flux}): If a smooth function $u$ satisfies 1) $\Delta_Nu\geq2\lambda$ on $N_{\reg}$ for a constant $\lambda>0$, and 2) $|\nabla_Nu|\leq2\mu(d_p)$ on $I_{\bar s}(p)$ for a function $\mu$, then $\log A$ grows at least at the rate $\lambda/\mu$:
    \begin{equation}\label{mc:eq:flux-ineq}
        A(s_1)\geq A(s_0)\exp\Bigl(\int_{s_0}^{s_1}\frac{\lambda}{\mu(\sigma)}\,\dd\sigma\Bigr),\qquad0<s_0<s_1\leq\bar s.
    \end{equation}
    We can intuitively understand it as follows. The outward flux of $\nabla u$ produced inside the ball $I_s(p)$, at the rate at least $2\lambda$ per unit volume, has to leave through the boundary of $I_s(p)$, where $|\nabla u|\leq2\mu(s)$; so the boundary has area at least $\frac{\lambda}{\mu(s)}A(s)$.
    
    (a) This is just volume monotonicity, which follows from \eqref{mc:eq:flux-ineq} with $u=|X-p|^2$.

    (b) Take $u=r^2$, and let $V=(0,z')=\pi_{\C^m}X$. Then $\nabla_N u=2V^T$ and, since $N$ is minimal, $\Delta_N u=2\operatorname{div}_NV$. Note that $\operatorname{div}_PV$ by definition is the trace $\tr(\pi_P\pi_{\C^m})$ for an $n$-plane $P$, while the full trace is $\tr\pi_{\C^m}=2m$. If $P$ is Lagrangian, then $JP=P^\perp$, and since $\pi_{\C^m}$ commutes with $J$, the trace restricted to $P$ is exactly half of the full trace. Hence as $N$ is Lagrangian,
    \begin{equation}\label{mc:eq:transverse-div}
        \operatorname{div}_NV=\tr\bigl(\pi_{T_XN}\pi_{\C^m}\bigr)=m\qquad\text{on }N_{\reg},
    \end{equation}
    so $\Delta_Nr^2=2m$. By assumption, $|\nabla_Nr^2|\leq2r\leq2t$ on $I_{\bar s}(p)$, so we may take $\lambda=m$ and $\mu(\sigma)\equiv t$.
\end{proof}

\begin{rk}[The role of the Lagrangian condition]\label{mc:rk:lagrangian}
    Note that $\dim (\C^m)^\perp=\dim \C^k = 2k$. Given an arbitrary $n$-plane $P$, one only has $\tr(\pi_P\pi_{\C^m})=n-\tr(\pi_P\pi_{(\C^m)^\perp})\geq n-2k=m-k$. Hence for a general area-minimizing current, the proof of (b) gives exponential growth only at the rate $(m-k)/t$, which is useful only when $k<m$. For $k\geq m$, the conclusion fails without the Lagrangian condition. Indeed, an $n$-plane contained in $\C^k\times\{0\}$ is minimal and stays in the tube $\{r\leq t\}$ forever, thus the exit-path Lemma~\ref{mc:lem:exit} below also fails for it.
\end{rk}

\begin{lem}[Exit paths]\label{mc:lem:exit}
    There exists $K\geq 1$ depending only on $\mfC$ satisfying the following property. If $N$ is a special Lagrangian current in $B_{10}$ satisfying the uniform density bound
    \begin{equation}\label{mc:eq:exit-density}
        \Theta_N(a,\rho)\leq 2\Theta_0\qquad\text{for all }a\in B_5,\ 0<\rho\leq\tfrac12,
    \end{equation}
    then for $t>0$ sufficiently small, every point $p\in N_{\reg}\cap B_4\cap \{r < t\}$ is joined to a point $q\in N_{\reg}\cap \{r > t\}$ by a path in $N_{\reg}$ of length less than $Kt$.
\end{lem}

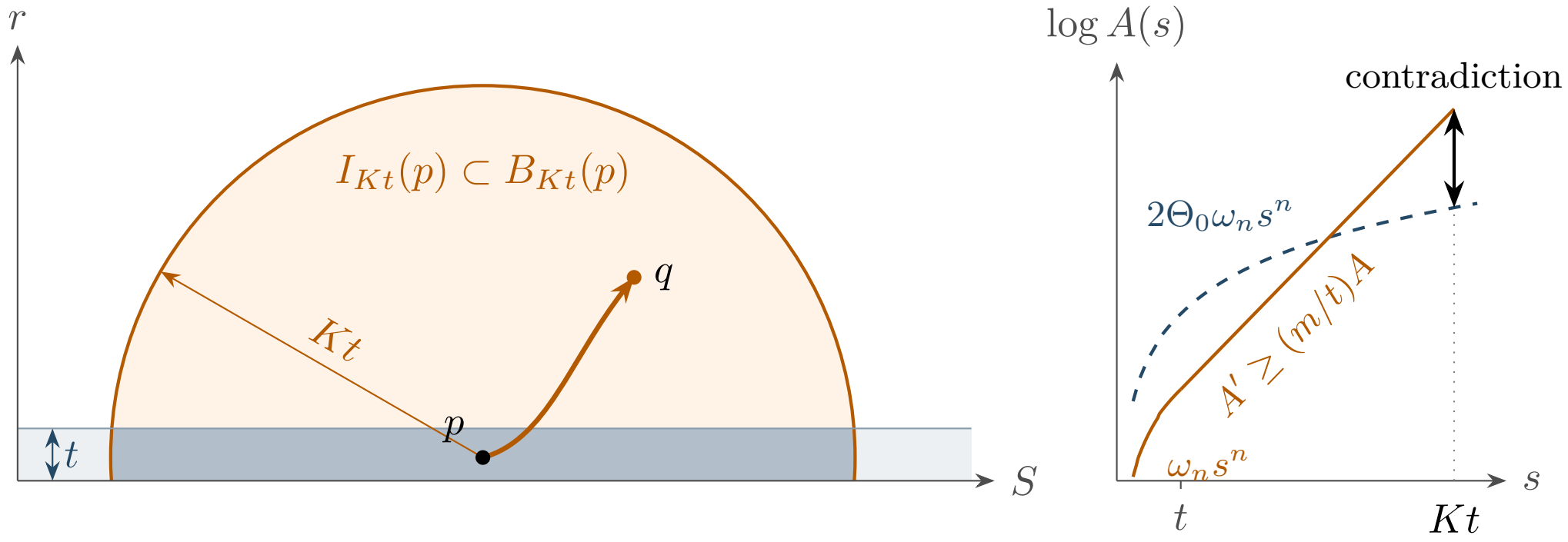
\begin{figure}[ht]
    \centering
    \begin{tikzpicture}[x=1cm,y=1cm,font=\small,>=Stealth]
        \path[use as bounding box] (-.45,-.75) rectangle (13.35,3.95);
        \fill[proofblue!8] (0,0) rectangle (8.2,.45);
        \begin{scope}
            \clip (0,0) rectangle (8.2,3.8);
            \fill[orange!10] (4,.2) circle (3.2);
            \begin{scope}
                \clip (4,.2) circle (3.2);
                \fill[proofblue!35] (0,0) rectangle (8.2,.45);
            \end{scope}
            \draw[orange!70!black,thick] (4,.2) circle (3.2);
        \end{scope}
        \draw[proofblue!55] (0,.45)--(8.2,.45);
        \draw[->,black!70] (0,0)--(8.4,0) node[right] {$S$};
        \draw[->,black!70] (0,0)--(0,3.75) node[above] {$r$};
        \draw[<->,proofblue] (.3,0)--(.3,.45) node[midway,right=-1pt] {$t$};
        \draw[->,orange!70!black] (4,.2)--(1.23,1.8) node[midway,above,sloped] {$Kt$};
        \draw[very thick,orange!70!black,-{Stealth[length=2.2mm]}]
          (4,.2) .. controls (4.55,.35) and (4.75,1.05) .. (5.3,1.75);
        \fill[black] (4,.2) circle (1.8pt);
        \node[above left=-1pt] at (3.95,.22) {$p$};
        \fill[orange!70!black] (5.3,1.75) circle (1.8pt);
        \node[right=1pt] at (5.3,1.75) {$q$};
        \node[orange!70!black] at (4,2.65) {$I_{Kt}(p)\subset B_{Kt}(p)$};
        \begin{scope}[shift={(9.45,0)}]
            \draw[->,black!70] (0,0)--(3.35,0) node[right] {$s$};
            \draw[->,black!70] (0,0)--(0,3.6) node[above] {$\log A(s)$};
            \draw[black!70] (.55,0)--(.55,-.07) node[below] {$t$};
            \draw[dotted,black!50] (2.9,0)--(2.9,2.35);
            \node[below] at (2.9,-.07) {$Kt$};
            \draw[dashed,proofblue,thick,domain=.14:3.1,samples=60] plot (\x,{2.35+.55*ln(\x/2.9)});
            \node[anchor=south west,text=proofblue,font=\footnotesize] at (.12,2.02) {$2\Theta_0\omega_ns^n$};
            \draw[orange!70!black,thick,domain=.14:.55,samples=30] plot (\x,{1.7+.55*ln(\x/2.9)});
            \node[anchor=north west,text=orange!70!black,font=\footnotesize] at (.3,.4) {$\omega_ns^n$};
            \draw[orange!70!black,thick] (.55,.786)--(2.9,3.2)
              node[pos=.3,below=2pt,sloped,font=\footnotesize] {$A'\geq(m/t)A$};
            \draw[<->,thick] (2.9,2.35)--(2.9,3.2);
            \node[anchor=south,font=\footnotesize] at (2.9,3.25) {contradiction};
        \end{scope}
    \end{tikzpicture}
    \caption{Lemma~\ref{mc:lem:exit}: volume comparison (schematic). Left: the intrinsic ball $I_{Kt}(p)$, if it stayed in the tube, would lie in the dark shaded part of $B_{Kt}(p)$. Right: lower bounds for $\log A(s)$ (solid) against the density bound (dashed).\\ Proposition~\ref{mc:lem:init}: the path from $p$ to $q$ (left) carries the smallness of $\beta-c$ into the tube via $|\beta(p)-c|\leq |\beta(q)-c|+\sup|\dd\beta|\,\operatorname{length}(p\rightsquigarrow q)$.}
    \label{mc:fig:exit-volumes}
\end{figure}

\begin{proof}
    Fix $K\geq 1$ in Step 3, depending only on $\mfC$. Take $t>0$ with $Kt\leq\frac12$. Fix $p\in N_{\reg}\cap B_4\cap \{r < t\}$, and suppose, contrary to the claim, that
    \begin{equation}\label{mc:eq:exit-inclusion}
        I_{Kt}(p)\subset\{r\leq t\}.
    \end{equation}
    We compare three growth rates of $A$ (Figure~\ref{mc:fig:exit-volumes}): it grows at least like $s^n$ up to $s=t$ (Step 1), at least exponentially from $s=t$ to $s=Kt$ because of \eqref{mc:eq:exit-inclusion} (Step 2), and at most like $s^n$ up to $s=Kt$ by \eqref{mc:eq:exit-density} (Step 3). The exponentially growing lower bound beats the polynomially growing upper bound once $K$ is large. Both lower bounds come from Lemma~\ref{mc:lem:intrinsic-growth}, applied with $U=B_{10}$ and $\bar s=Kt$; note that $\overline B_{Kt}(p)\subset B_5$.

    \emph{Step 1: Euclidean growth.} By Lemma~\ref{mc:lem:intrinsic-growth}(a),
    \begin{equation}\label{mc:eq:intrinsic-volume}
        A(t)\geq\omega_nt^n.
    \end{equation}

    \emph{Step 2: exponential growth in the tube.} By \eqref{mc:eq:exit-inclusion}, we can apply Lemma~\ref{mc:lem:intrinsic-growth}(b) with $s_0=t$ and $s_1=Kt$, which as noted in Remark~\ref{mc:rk:lagrangian} relies on the Lagrangian condition. Together with \eqref{mc:eq:intrinsic-volume},
    \begin{equation}\label{mc:eq:exit-doubling}
        A(Kt)\geq e^{m(K-1)}A(t)\geq e^{m(K-1)}\omega_nt^n.
    \end{equation}

    \emph{Step 3: bounded density.} Now fix $K\geq1$ with $e^{m(K-1)}>2\Theta_0K^n$; it depends only on $\mfC$. Since $I_{Kt}(p)\subset B_{Kt}(p)$, $p\in B_5$ and $Kt\leq\frac12$, \eqref{mc:eq:exit-density} gives $A(Kt)\leq2\Theta_0\,\omega_n(Kt)^n$. Together with \eqref{mc:eq:exit-doubling} this gives $e^{m(K-1)}\leq2\Theta_0K^n$, which is a contradiction to our choice of $K$.
\end{proof}

\begin{prop}[Initialization]\label{mc:lem:init}
    Let $N_i$ be exact special Lagrangian currents in $B_{10}$ converging weakly to $\mfC$. Then there are constants $c_i$ such that
    \begin{equation}\label{mc:eq:initial-beta}
        \sup_{N_{i,\reg}\cap B_4}|\beta_i-c_i|\longrightarrow0.
    \end{equation}
    Consequently, for large $i$ the currents $N_i$ are admissible, and $\cE(N_i,1)\to0$.
\end{prop}
\begin{proof}
    We use two consequences of the weak convergence.
    \begin{itemize}
        \item \emph{Smooth convergence away from the axis.} By Allard regularity~\cite{Allard} (compare~\cite[Lemma~3.1]{CL}), for each fixed $t>0$ and $i$ sufficiently large, $N_i\cap B_8\cap\{r>t/3\}$ is a smooth graph over $\mfC$, converging smoothly to $\mfC$.
        \item \emph{Uniform density bound.} By Lemma~\ref{mc:lem:calibrated-convergence} with $\delta=1$, for $i$ sufficiently large, $N_i$ satisfy the density bound \eqref{mc:eq:exit-density} of Lemma~\ref{mc:lem:exit}.
    \end{itemize}

    \emph{Step 1: away from the axis.} Fix a point $(0,z'_*)\in\mfC$ with $|z'_*|=1$. Let $q_i$ be the corresponding point of the graph $N_i$ and put $c_i=\beta_i(q_i)$. Fix $t>0$. By smooth convergence, $|\dd\beta_i|=\tfrac12|X^\perp|\to0$ uniformly on $N_i\cap B_8\cap\{r>t/3\}$. Since $\Sigma$ is connected and $N_i$ is a small graph over $\mfC$, every point in $N_i\cap\overline B_6\cap\{r\geq t\}$ can be joined to $q_i$ by a path in $N_i\cap B_8\cap\{r>t/2\}$ of length at most $C$, a constant only depending on $\mfC$. Integrating $\dd\beta_i$ along these paths gives
    \begin{equation}\label{mc:eq:initial-away}
        \sup_{N_{i,\reg}\cap B_6\cap\{r\geq t\}}
        |\beta_i-c_i|\longrightarrow0.
    \end{equation}

    \emph{Step 2: inside the tube.} Let $t>0$ be small enough so Lemma~\ref{mc:lem:exit} applies. If $p\in \{r<t\}$, then by Lemma~\ref{mc:lem:exit}, for all $i$ large enough, there is a path in $N_{i,\reg}$ of length less than $Kt$ from $p$ to a point $q$ with $r(q)>t$. This path stays in $B_{Kt}(p)\subset B_6$, where $|\nabla\beta_i|\leq \frac12|X|\leq3$, so
    \[
        |\beta_i(p)-c_i|\leq|\beta_i(q)-c_i|+3Kt.
    \]
    Since $q\in B_6\cap\{r\geq t\}$, together with \eqref{mc:eq:initial-away} and letting $t\downarrow0$ proves \eqref{mc:eq:initial-beta}.

    \emph{Step 3: the error.} Weak convergence implies Hausdorff convergence and $|y|$ vanishes on $\mfC$, so $Y\to0$. The quantities $F$ and $B$ are normalized $L^2$ integral norms over $\mfC\cap B_2\cap\{r>2\tau\}$ and over $N_i\cap B_4$, and both have bounded volume, so it suffices to show that the sup norms tend to zero. Replace $\beta_i$ by the Liouville potential $\beta_i-c_i$. This replaces the normalized potential $f_i$ by $f_i-c_i$, and by \eqref{mc:eq:initial-beta} the new Liouville potential satisfies $\sup_{N_{i,\reg}\cap B_4}|\beta_i|\to0$. Together with $\dd f_i\to0$ on the graphical region by smooth convergence, we have
    \[
        f_i=\beta_i+\tfrac12 R\,\partial_R f_i\longrightarrow0
    \]
    uniformly. Hence $N_i$ is admissible, with error $\cE(N_i,1)\leq\bigl(F^2+B^2+Y^2\bigr)^{1/2}\to0$.
\end{proof}

Conversely, small error also implies weak closeness.

\begin{prop}[Small error implies weak closeness]\label{mc:prop:converse}
    Let $N_i$ be admissible currents with errors $e_i\to0$. Then $N_i\to\mfC$ in $B_1$ as currents and as varifolds, and $\cH^n\llcorner N_i\to\cH^n\llcorner\mfC$; away from $S$ the convergence is smooth. In particular, if $N$ is admissible with error $0$, then $N=\mfC$ in $B_1$.
\end{prop}

The full proof is given in Appendix~\ref{app:mass} and we give a sketch here. By Lemma~\ref{mc:lem:local-mass}(b), the sequence has uniform volume bound, so a subsequence converges to a limit $N_\infty$. On one hand, since $\beta,y_i$ converge to zero in $L^2$, $N_\infty$ is invariant under dilation, so it's a cone. On the other hand, since $f$ converges to $0$ on the graphical region, $N_\infty = \mfC$ there. Together, $N_\infty = \mfC$ in the entire ball.

\begin{rk}[Equivalence of convergences]\label{mc:rk:equivalence}
    By Propositions~\ref{mc:lem:init} and~\ref{mc:prop:converse}, weak convergence to $\mfC$ and convergence of the error to zero are equivalent, up to shrinking the ball. Since weak convergence already implies convergence as stationary varifolds and of the mass measures (Section~\ref{sec:framework}), and convergence of the error, with graphical propagation down to a tube of radius $C\sqrt{e_i}\rightarrow 0$ implies smooth convergence as graphs over $\mfC\setminus S$, all these notions are equivalent.
\end{rk}

\subsection{Currents with small error}\label{mc:sec:small-error}
In this section, we describe the quantitative statements on the growth rate of the graph, flatness of the singular set, and $L^2$ non-concentration on $\beta$ and $y$ (Proposition~\ref{mc:prop:propagation}). By Proposition~\ref{mc:lem:init}, the description applies in particular to currents which are weakly close to $\mfC$. We first record an elementary covering estimate.

\begin{lem}[Volume in a tube]\label{mc:lem:tube}
    Let $N$ be a special Lagrangian current in $B_{4/3}$ with $\cH^n(N\cap B_{4/3})\leq\Lambda$, and suppose that $|y|\leq t$ on $\supp N\cap B_1$ for some $0<t\leq1/24$. Then
    \begin{equation}\label{mc:eq:tube-mass}
        \cH^n(N\cap B_1\cap\{r<t\})\leq C\Lambda\,t^m,\qquad C=C(n,k).
    \end{equation}
\end{lem}
\begin{proof}
    By monotonicity, $\cH^n(N\cap B_s(a))\leq8^n\Lambda s^n$ for $a\in B_1$ and $s\leq1/8$. The set $\supp N\cap B_1\cap\{r<t\}$ lies within distance $2t$ of $S\cap B_1$, so it is covered by $Ct^{-k}$ balls of radius $3t$ centered on $S\cap B_1$, whose total volume is at most $C\Lambda t^{-k}t^n$.
\end{proof}

Let
\[
    \rho_0=\tfrac3{16}.
\]

\begin{prop}[Structure of currents with small error]\label{mc:prop:propagation}
    There are $\epsilon_1>0$ and $C$, depending only on $\Sigma$ and $k$, such that every admissible current $N$ with error $e\leq\epsilon_1$, normalized by a minimizing constant, has the following properties.
    \begin{enumerate}
        \item[\textup{(a)}] \textup{(Growth bound of the graph and its potential.)} $N$ is graphical over $\mfC\cap B_{\rho_0}\cap\{r>t_e\}$ for some $t_e\leq C\sqrt e$, and its potential satisfies
            \begin{equation}\label{mc:eq:prop-f}
                r^{-2}|f|+r^{-1}|\dd f|+|D^2f|\leq Ce(1+r^{-2}).
            \end{equation}
            Moreover, for every compact $K\subset\mfC\cap B_{\rho_0}\setminus S$ and $j$, there are $C_{K,j}$ and $\epsilon_{K,j}>0$ such that
            \begin{equation}\label{mc:eq:higher-estimate}
                \norm{f}_{C^j(K)}\leq C_{K,j}\,e\qquad\text{if }e\leq\epsilon_{K,j}.
            \end{equation}
        \item[\textup{(b)}] \textup{(Singular set must live in a radius $\sqrt{e}$-tube.)} With $c_0=\rho_0/4$,
            \begin{equation}\label{mc:eq:singular-localization}
                \sing N\cap B_{c_0}\subset\{X:\dist(X,S)\leq C\sqrt e\}.
            \end{equation}
        \item[\textup{(c)}] \textup{(Non-concentration.)} For $Ce\leq t\leq1/24$, the $L^2$ norms of $\beta$ and $y$ over the tube $\{r<t\}$ are at most $Ce^2t^m$:
            \begin{equation}\label{mc:eq:tube-normalized}
                \int_{N\cap B_1\cap\{r<t\}}\beta^2
                +\int_{N\cap B_1\cap\{r<t\}}|y|^2\leq Ce^2t^m.
            \end{equation}
    \end{enumerate}
\end{prop}

The exponent $\tfrac12$ in (a) and (b) is responsible for the relation $\alpha=\sigma_0/2$ in the main theorem. Part (b) is about all singular points of $N$, whatever their density.

\begin{proof}
    (a). We verify the hypotheses of Proposition~\ref{prop:CL} at the scale $\rho=1/8$, which follow from the convergence of admissible currents with small error, or equivalently from weak convergence (Proposition~\ref{mc:prop:converse}), at the appropriate scale: (P2) holds by Lemma~\ref{mc:lem:calibrated-convergence} if $\epsilon_1$ is small enough. (P3) holds with $B+Y\leq Ce$ by the definition of the error. In (P1), the $C^1$ bound for the graph holds by Allard regularity, and $F\leq Ce$ follows by integrating \eqref{mc:eq:radial-transfer} inwards from the original graphical region, using $|\beta|+|y|\leq Ce$ from Lemma~\ref{mc:lem:local-mass}(a).

    Proposition~\ref{prop:CL} now shows that $N$ is graphical over $\mfC\cap B_{3/16}\cap\{r>t_e\}$ with $t_e^2\leq Ce$, and its estimate is \eqref{mc:eq:prop-f}. If $e\leq\epsilon_{K,j}$, the slope on a neighborhood of $K$ is below the threshold of Lemma~\ref{lem:interior}, which then gives interior estimates \eqref{mc:eq:higher-estimate}.

    (b). By (a), all of $N$ in $B_{c_0}$ outside the tube $\{r\leq C\sqrt e\}$ is a smooth graph, so singular points satisfy $r\leq C\sqrt e$; and $|y|\leq Ce$ on $\supp N\cap B_2$ by Lemma~\ref{mc:lem:local-mass}(a).

    (c). By Lemma~\ref{mc:lem:local-mass}, $\cH^n(N\cap B_{3/2})\leq C$ and $|y|\leq Ce\leq t$ on $\supp N\cap B_2$, so Lemma~\ref{mc:lem:tube} gives $\cH^n(N\cap B_1\cap\{r<t\})\leq Ct^m$. Since $|\beta|+|y|\leq Ce$, this gives \eqref{mc:eq:tube-normalized}.
\end{proof}

\subsection{Closeness along the axis}\label{mc:sec:axis}
By compactness, Proposition~\ref{mc:lem:init} holds uniformly over the centers in a compact part of the axis. We may now record quantitative closeness in a form which no longer refers to the weak topology. Let
\[
    \rho_*=\tfrac1{100}.
\]

\begin{defn}[$\varepsilon$-closeness]\label{mc:def:close}
    Let $N$ be an exact special Lagrangian current in $B_2$, and $\varepsilon>0$. We say that $N$ is \emph{$\varepsilon$-close to $\mfC$} if
    \begin{enumerate}
        \item[\textup{(a)}] \textup{(At the axis.)} for every $u\in S\cap\overline B_{3/2}$ the current $\rho_*^{-1}(N-u)$ is admissible with error at most $\varepsilon$;
        \item[\textup{(b)}] \textup{(Away from the axis.)} the part of $N$ in $B_{15/8}\cap\{\dist(X,S)\geq\rho_*/32\}$ is the graph of a smooth normal section of $\mfC_{\reg}$ with $C^2$ norm at most $\varepsilon$.
    \end{enumerate}
\end{defn}

\begin{figure}[ht]
    \centering
    \begin{tikzpicture}[x=1.7cm,y=1.7cm,font=\small,>=Stealth]
        \begin{scope}
            \clip (1.875,0) arc (0:180:1.875)--cycle;
            \fill[orange!15] (-2,.05) rectangle (2,2);
        \end{scope}
        \draw[orange!70!black,thick] (1.875,0) arc (0:180:1.875);
        \draw[orange!70!black] ({-sqrt(1.875^2-.0025)},.05)--({sqrt(1.875^2-.0025)},.05);
        \draw[black!50] (2,0) arc (0:180:2);
        \draw[black!45,dashed] (1.5,0) arc (0:180:1.5);
        \draw[black!70] (-2.2,0)--(2.2,0);
        \node[anchor=west] at (2.2,0) {$S$};
        \node[black!60,anchor=south east] at ({2*cos(135)},{2*sin(135)}) {$B_2$};
        \node[orange!70!black] at (0,1.69) {$B_{15/8}$};
        \node[black!60,anchor=north east] at ({1.5*cos(62)},{1.5*sin(62)}) {$B_{3/2}$};
        \foreach \j in {0,...,15}
          \filldraw[fill=proofblue!28,draw=proofblue!70] ({-1.5+.2*\j+.17},0) arc (0:180:.17);
        \filldraw[fill=proofblue!55,draw=proofblue,thick] (.87,0) arc (0:180:.17);
        \draw[proofblue,very thick] (-1.5,0)--(1.5,0);
        \fill[proofblue!70!black] (.7,0) circle (1.3pt);
        \node[below=1pt] at (.7,0) {$u$};
        \node[align=center,fill=orange!15,inner sep=2pt,text=orange!60!black] at (0,.78)
          {(b) graph over $\mfC$\\ with $C^2$ norm $\leq\varepsilon$};
        \node[anchor=south,font=\footnotesize,text=proofblue!90!black,inner sep=1pt] at (.7,.18) {$B_{4\rho_*}(u)$};
        \node[anchor=north,align=center,text=proofblue!90!black] at (0,-.3)
          {(a) for every $u\in S\cap\overline B_{3/2}$:\\ $\rho_*^{-1}(N-u)$ is admissible with error $\leq\varepsilon$};
    \end{tikzpicture}
    \caption{Definition~\ref{mc:def:close}. Condition (a) gives information inside the tube around the axis: at every $u\in S\cap\overline B_{3/2}$, the current is admissible at scale $\rho_*$ with error at most $\varepsilon$ around $u$ (blue). Condition (b) says that, away from the thin tube $\{\dist(X,S)<\rho_*/32\}$, the current is a $C^2$-small graph over $\mfC$ on all of $B_{15/8}$ (orange).}
    \label{mc:fig:close}
\end{figure}
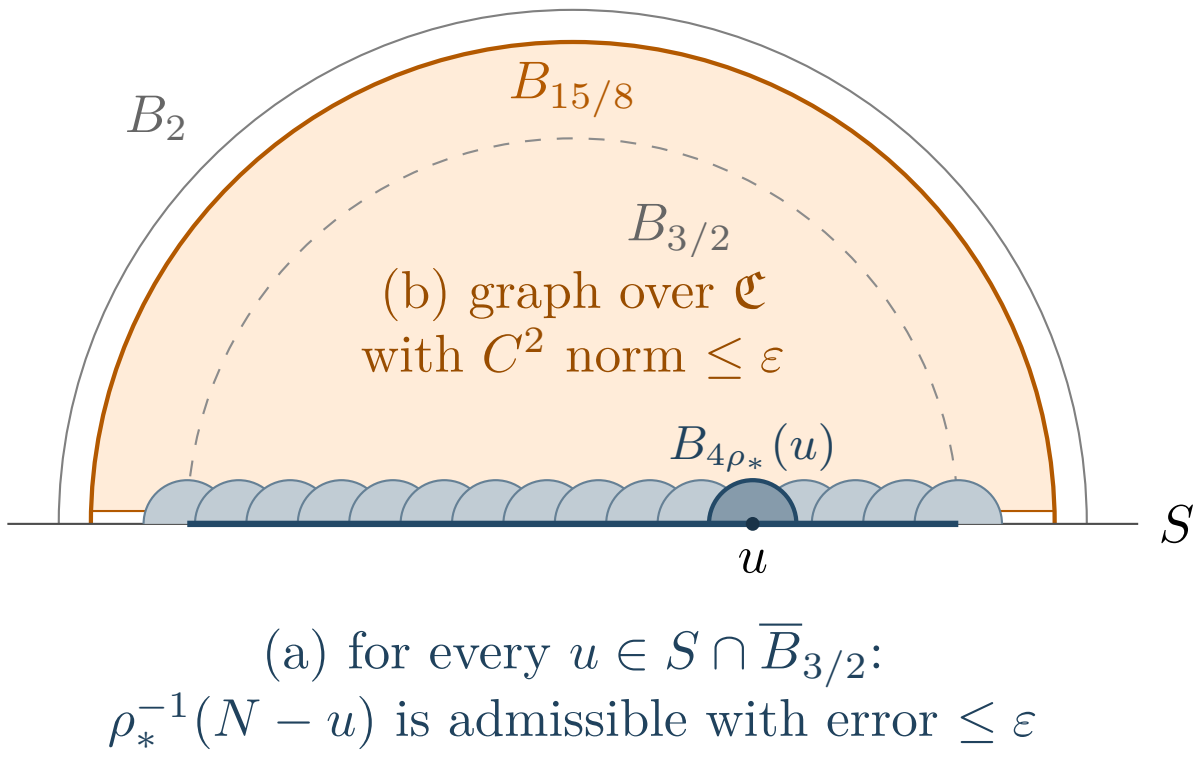

Note that $B_{10\rho_*}(u)\subset B_2$ for $u\in\overline B_{3/2}$, so (a) makes sense; and (a) is a condition at every point of the axis in $B_{3/2}$, at the much smaller fixed scale $\rho_*$ (Figure~\ref{mc:fig:close}). Part (b) is only used to describe $N$ on the part far from the axis.

Conditions (a) and (b) of $\varepsilon$-closeness only involve $N$ in a fixed ball $B_{\rho'}$ with $\tfrac{15}{8}<\rho'<2$. By the calibration argument in the proof of Lemma~\ref{mc:lem:calibrated-convergence}, the mass of a special Lagrangian current $N$ in $B_{\rho'}$ is uniformly bounded on a weak neighborhood of $\mfC$. Since the weak topology is metrizable on currents of bounded mass, the following proposition follows from the sequence result in Proposition~\ref{mc:lem:init}.

\begin{prop}[Weak closeness implies $\varepsilon$-closeness]\label{mc:lem:weak-init}
    For every $\varepsilon>0$ there is a weak neighborhood of $\mfC$ on $B_2$ such that every exact special Lagrangian $N$ in this neighborhood is $\varepsilon$-close to $\mfC$.
\end{prop}
\begin{proof}
    Suppose (a) failed for exact special Lagrangian currents $N_i\to\mfC$ on $B_2$, then there are centers $u_i\in S\cap\overline B_{3/2}$ such that
    \[
        M_i=\rho_*^{-1}(N_i-u_i)
    \]
    is not admissible with error at most $\varepsilon$. Passing to a further subsequence, $u_i\to u_*\in S\cap\overline B_{3/2}$. The currents $M_i$ converge to $\mfC$ and satisfy the hypotheses of Proposition~\ref{mc:lem:init}, which means $M_i$ is admissible for $i$ sufficiently large, contradiction. Suppose (b) failed for a sequence, we contradict Allard regularity. This completes the proof.
\end{proof}

For $\varepsilon$-close currents, Proposition~\ref{mc:prop:propagation}(b), applied at every point of the axis, traps all the singular points in $B_{3/2}$ in a tube of radius $O(\sqrt{\varepsilon})$.

\begin{cor}[Singular points of an $\varepsilon$-close current]\label{mc:cor:sing-tube}
    If $N$ is $\varepsilon$-close to $\mfC$ with $\varepsilon\leq\epsilon_1$, then
    \[
        \sing N\cap B_{3/2}\subset\{X:\dist(X,S)\leq C\rho_*\sqrt\varepsilon\}.
    \]
\end{cor}
\begin{proof}
    Let $X\in\sing N\cap B_{3/2}$. By Definition~\ref{mc:def:close}(b), $\dist(X,S)<\rho_*/32$. Let $u=\pi_SX$, so that $|u|<3/2$, and apply Proposition~\ref{mc:prop:propagation}(b) to $\rho_*^{-1}(N-u)$, which is admissible with error at most $\varepsilon$. The point $\rho_*^{-1}(X-u)$ is singular and lies in $B_{1/32}\subset B_{c_0}$, since $c_0=3/64$. Hence $\dist(X,S)\leq C\rho_*\sqrt\varepsilon$.
\end{proof}

Section~\ref{mc:sec:improvement} and Proposition~\ref{mc:prop:center} concern a single admissible current and $\varepsilon$-closeness is only used in Theorem~\ref{mc:cor:uniform-output} where the iteration is run simultaneously at every point of the axis.

\section{The improvement step}\label{mc:sec:improvement}

As a summary so far, weak closeness has been converted into admissibility with small error. A priori, weak closeness only gives smooth graphical closeness away from the axis by Allard regularity, and says nothing quantitative inside a tube around the axis, where $N$ need not be a graph over $\mfC$. The terms $B$ and $Y$ of the error are integrals over all of $N$, including the part inside the tube, so admissibility gives information near the axis, in terms of $\beta$ and $y$. Graphical propagation then turns the smallness of $B$ and $Y$ back into graphical closeness, up to a distance $C\sqrt e$ from the axis (Proposition~\ref{mc:prop:propagation}).

These estimates do not give decay. At a smaller scale $s\geq C\sqrt e$, \eqref{mc:eq:prop-f} and Lemma~\ref{mc:lem:local-mass} only bound the error $\cE(N,s)$ by $Ce\,s^{-2}$, the rate at which a constant in the potential grows in the scale-invariant error; translations and rotations of $\mfC$ contribute $s^{-1}$ and $s^0$ (see the table in Section~\ref{sec:outline}). The following proposition removes these modes of degree at most two, by renormalizing the Liouville potential and translating and rotating the reference cylinder by amounts comparable to the error. What remains decays, so the error at a definite smaller scale is smaller by a definite factor. 

\begin{prop}[Improvement]\label{mc:prop:improvement}
    Fix $\vartheta\in(0,1/64)$ and $C_0<\infty$, depending only on $\Sigma$ and $k$, as chosen in the proof below. There is a constant $\epsilon_*>0$, depending only on $\Sigma$ and $k$, with the following property. If $N$ is admissible with error
    \[
        0<e\leq\epsilon_*,
    \]
    then there are $a\in S^\perp$ and $A\in\mathfrak{su}(n)$ with
    \begin{equation}\label{mc:eq:fit-size}
        |a|+|A|\leq C_0\,e
    \end{equation}
    such that the current
    \begin{equation}\label{mc:eq:one-step-current}
        N'=\vartheta^{-1}\exp(-A)(N-a)
    \end{equation}
    is admissible, with error
    \begin{equation}\label{mc:eq:contraction}
        \cE(N',1)\leq q\,e.
    \end{equation}
\end{prop}

\begin{rk}\label{rk:tilted}
    Translations along $S$ preserve $\mfC$, so the translation $a$ is only determined modulo $S$. In particular, instead of taking $a$ in $T=S^\perp$ we may take it in any slightly tilted complement $G^{-1}T$, where $G\in SU(n)$ is close to the identity. This will keep all the centers along the iteration in Section~\ref{mc:sec:iteration} in a fixed ambient transverse slice.
\end{rk}

As a comparison, this proposition does not assume that $0\in\supp N$, nor any bound on the density or the volume of $N$ while in~\cite{CL}, the similar statement~\cite[Proposition~4.5]{CL} has a fixed center with a hypothesis on the volume excess at that center to rule out non-constant sub-quadratic modes. Here, those modes are removed by translation $a$, thus the center moves.

The proof is by contradiction and occupies the rest of this section. We consider admissible currents $N_i$ with errors $e_i\to0$, show that $f_i/e_i$ converges to a harmonic function $h$ on $\mfC$ (Section~\ref{mc:sec:compact}), which can be Fourier expanded into lower modes and decaying higher modes (Section~\ref{mc:sec:linear}). We then remove the lower modes by changing the reference cylinder and obtain decay (Section~\ref{mc:sec:refit}).

\subsection{Harmonic functions on the cylinder}\label{mc:sec:linear}
We expand harmonic functions on $\mfC$ using Lemma~\ref{mc:lem:stable-cylinder}, with degree $d$ terms contributing $s^{d-2}$ to the normalized error at scale $s$ (see Table~\ref{tab:intro-modes}).

\begin{lem}[Harmonic functions on $\mfC$]\label{mc:lem:expansion}
    Let $h\in W^{1,2}((\mfC\setminus S)\cap B_{\rho_0})$ be harmonic.
    \begin{enumerate}
        \item[\textup{(i)}] On smaller balls, $h$ decomposes $L^2$-orthogonally as
            \begin{equation}\label{mc:eq:decomp}
                h=c+\ell_a+q_A+h_+,
            \end{equation}
            where $c\in\R$, $a\in S^\perp$, $A\in\mathfrak{su}(n)$, and $h_+$ is a sum of homogeneous harmonic functions of degrees at least $2+\gamma$, with $\gamma$ as in \eqref{eq:gap}.
        \item[\textup{(ii)}] The parameters can be chosen so that
            \begin{equation}\label{mc:eq:quad-split}
                |c|+|a|+|A|\leq C\norm{h}_{L^2(\mfC\cap B_{1/8})}.
            \end{equation}
        \item[\textup{(iii)}] If $|h|\leq C_1$ and $|\dd h|\leq C_1r^{-1}$ on $\mfC\cap B_{\rho_0}$, then for $0<s<1/64$
            \begin{multline}\label{mc:eq:linear-decay}
                (2s)^{-n-4}\norm{h_+}_{L^2(\mfC\cap B_{2s})}^2
                +(4s)^{-n-4}\norm{\cB h_+}^2_{L^2(\mfC\cap B_{4s})}\\
                +(4s)^{-n-2}\norm{\nabla_xh_+}^2_{L^2(\mfC\cap B_{4s})}
                \leq C\,C_1^2\,s^{2\gamma}.
            \end{multline}
    \end{enumerate}
\end{lem}
\begin{proof}
    \emph{The expansion \eqref{mc:eq:decomp}.} A harmonic function in $W^{1,2}((\mfC\setminus S)\cap B_{\rho_0})$ is a sum of homogeneous harmonic functions of the form \eqref{mc:eq:degrees}. This is the Fourier expansion used in~\cite[Proposition~4.5]{CL}; it follows from Simon's analyticity result~\cite[Appendix~1]{Simon94}. Lemma~\ref{mc:lem:stable-cylinder} then proves (i).

    \emph{The bound \eqref{mc:eq:quad-split}.} By Lemma~\ref{mc:lem:stable-cylinder}, $a\mapsto\ell_a$ is an isomorphism from $S^\perp$ onto $\cH_1(\mfC)$, and $A\mapsto q_A$ is a linear surjection from $\mathfrak{su}(n)$ onto $\cH_2(\mfC)$. Since these spaces are finite-dimensional, the surjection has a linear right inverse $L$, and we may choose $A=L(q_A)$ in \eqref{mc:eq:decomp}, then together with orthogonality, $|a|\leq C\norm{\ell_a}_{L^2}\leq C\norm{h}_{L^2}$ and $|A|\leq C\norm{q_A}_{L^2}\leq C\norm{h}_{L^2}$, with $C$ depending only on $\mfC$.

    \emph{Decay \eqref{mc:eq:linear-decay}.} Write $h_+=\sum_{d\geq2+\gamma}h_d$. Since $h_d$ is homogeneous of degree $d$, we have
    \[
        \int_{\mfC\cap B_s}h_d^2=s^{n+2d}\int_{\mfC\cap B_{1}}h_d^2.
    \]
    $\cB h_d=(1-d/2)h_d$, and $\partial_{x_j}h_d$ are also homogeneous of degree $d$ and $d-1$. A Caccioppoli inequality as in \eqref{mc:eq:energy} for $h$ between $B_{2\rho_0/3}$ and $B_{\rho_0}$ together with the assumptions $|h|\leq C_1$ on $B_{\rho_0}$ give
    \[
        \norm{h_+}_{L^2(B_{2\rho_0/3})}+
        \norm{\cB h_+}_{L^2(B_{2\rho_0/3})}+
        \norm{\nabla_xh_+}_{L^2(B_{2\rho_0/3})}\leq C\norm{h}_{L^2(B_{\rho_0})} \leq C\sup_{B_{\rho_0}}|h| = C\,C_1,
    \]
    and \eqref{mc:eq:linear-decay} follows by scaling each homogeneous component down to $B_{4s}$ or $B_{2s}$ and $d\geq 2+\gamma$.
\end{proof}

\subsection{The blow-up limit}\label{mc:sec:compact}
In this subsection, we show that if $e_i\searrow 0$, then $f_i$, $\beta_i$ and $y_i$, each divided by the error $e_i$, converge respectively to $h$, $\cB h$ and $-\nabla_xh$ for a harmonic function $h$ on $\mfC$, both smoothly on compact subsets away from $S$ and in $L^2$. More precisely, their $L^2$ norms converge and no part of the $L^2$ norm concentrates in thin tubes around $S$.

\begin{prop}[Blow-up]\label{mc:prop:compactness}
    Let $N_i$ be admissible currents with errors $e_i\searrow0$. For large $i$, $N_i$ is graphical over $\mfC\cap B_{\rho_0}\cap\{r>t_i\}$ with $t_i\to0$, and after passing to a subsequence:
    \begin{enumerate}
        \item[\textup{(i)}] \textup{(Smooth convergence.)} On compact subsets of $\mfC\cap B_{\rho_0}\setminus S$,
            \begin{equation}\label{mc:eq:limit-triple}
                \frac{f_i}{e_i}\longrightarrow h,
                \qquad
                \frac{\beta_i}{e_i}\longrightarrow\cB h,
                \qquad
                \frac{y_i}{e_i}\longrightarrow-\nabla_xh
            \end{equation}
            smoothly, where $h\in W^{1,2}((\mfC\setminus S)\cap B_{\rho_0})$ is harmonic and satisfies
            \begin{equation}\label{mc:eq:h-bounds}
                |h|\leq C,\qquad |\dd h|\leq Cr^{-1}.
            \end{equation}
        \item[\textup{(ii)}] \textup{(Strong $L^2$ convergence.)} For every $s<\rho_0$,
            \[
                \begin{aligned}
                    \norm{f_i/e_i}_{L^2(\mfC\cap B_s\cap\{r>t_i\})}&\longrightarrow\norm{h}_{L^2(\mfC\cap B_s)},\\
                    \norm{\beta_i/e_i}_{L^2(N_i\cap B_s)}&\longrightarrow\norm{\cB h}_{L^2(\mfC\cap B_s)},\\
                    \norm{y_i/e_i}_{L^2(N_i\cap B_s)}&\longrightarrow\norm{\nabla_xh}_{L^2(\mfC\cap B_s)}.
                \end{aligned}
            \]
    \end{enumerate}
\end{prop}

\begin{proof}
    (i) By Proposition~\ref{mc:prop:propagation}(a), given a sequence of admissible currents $N_i$ with error $e_i\searrow0$, for large $i$, $N_i$ is graphical over $\mfC\cap B_{\rho_0}\cap\{r>t_i\}$ with $t_i\to0$, and $\norm{f_i}_{C^j(K)}\leq C_{K,j}e_i$ on compact subsets $K$ of $\mfC\cap B_{\rho_0}\setminus S$. Hence in each chart $f_i/e_i$ converges smoothly along a subsequence. By \eqref{eq:overlap} the potentials in overlapping charts differ by a higher order of smallness $O(e_i^2)$, so the limits agree on overlaps and define a single function $h$. Dividing $\Delta f_i=Q(\dd f_i,D^2f_i)$ by $e_i$ and sending $e_i\searrow 0$, we get $h$ is harmonic away from $S$, and \eqref{mc:eq:prop-f} gives \eqref{mc:eq:h-bounds}. The bound $h\leq C(1+r^2)$ is also inherited from the sequence with \eqref{mc:eq:prop-f}, and since $m>2$, the function $r^{-2}$ is integrable on $(\mfC\setminus S)\cap B_{\rho_0}$, so $h\in W^{1,2}$. On the graphs, \eqref{mc:eq:CLidentities} gives $\beta_i=\cB f_i$ and $y_i=-\nabla_xf_i$, so the convergence of $\beta_i/e_i$ and $y_i/e_i$ follows from that of $f_i/e_i$.

    (ii) Fix $s<\rho_0$. By \eqref{mc:eq:prop-f} and \eqref{mc:eq:h-bounds}, $|f_i/e_i|$ and $|h|$ are bounded, so the squared $L^2$ norms inside a tube are bounded by the volume $C\cH^n(\mfC\cap B_1\cap\{r<t\})\leq Ct^m$. Then
    \begin{equation}\label{mc:eq:hL2}
        \norm{h}_{L^2(\mfC\cap B_s)} = \lim_{t\rightarrow 0} \bigl(\norm{h}_{L^2(\mfC\cap B_s\cap\{r>t\})} + O(t^m) \bigr)= \lim_{t\rightarrow 0} \norm{h}_{L^2(\mfC\cap B_s\cap\{r>t\})},
    \end{equation}
    and for sufficiently large $i$ such that $t_i \leq t$,
    \begin{equation}\label{mc:eq:f/eL2}
        \norm{f_i/e_i}_{L^2(\mfC\cap B_s\cap\{r>t\})} \leq \norm{f_i/e_i}_{L^2(\mfC\cap B_s\cap\{r>t_i\})} \leq \norm{f_i/e_i}_{L^2(\mfC\cap B_s\cap\{r>t\})} + Ct_i^m - Ct^m.
    \end{equation}
    Sending $i\to\infty$ and then $t\to 0$ in \eqref{mc:eq:f/eL2}, together with \eqref{mc:eq:hL2} gives
    \[
        \lim_{i\to\infty}\norm{f_i/e_i}_{L^2(\mfC\cap B_s\cap\{r>t_i\})} = \lim_{t\rightarrow 0} \norm{h}_{L^2(\mfC\cap B_s\cap\{r>t\})} = \norm{h}_{L^2(\mfC\cap B_s)}.
    \]
    The other two convergences are analogous.
\end{proof}

\subsection{Changing the reference cylinder}\label{mc:sec:refit}
Suppose $N$ is a graph over $\mfC$ with potential $f$ of size $e$. If we move it to $\widehat N$ by a small translation $ea$ and rotation $eA$ of size $e$, and adjust the Liouville constant by a constant $ec$ of size $e$, then the potential of $\hat N$ over $\mfC$ should change by $e(c+\ell_a+q_A) + O(e^2)$. Thus we get the following lemma.

\begin{lem}[Change of reference]\label{mc:lem:chart-refit}
    Let $e_i\searrow0$, let $K\Subset K'$ be compact subsets of $\mfC\setminus S$, and let $N_i$ be exact special Lagrangian currents graphical over $K'$ with potentials satisfying
    \[
        \norm{f_i}_{C^4(K')}\leq C e_i.
    \]
    Let $a_i\in\C^n$, $A_i\in\mathfrak{su}(n)$ and $c_i\in\R$ be bounded, and put
    \begin{equation}\label{mc:eq:fit-def}
        \widehat N_i=\exp(-e_iA_i)(N_i-e_i a_i),
    \end{equation}
    with the Liouville potential \eqref{mc:eq:centerprimitive} renormalized by $-e_ic_i$,
    \begin{equation}\label{mc:eq:refit-beta}
        \widehat\beta_i\bigl(\exp(-e_iA_i)(X-e_i a_i)\bigr)
        =\beta_i(X)-\tfrac12e_i\,\omega(a_i,X)-e_i c_i.
    \end{equation}
    Then for $i$ sufficiently large, $\widehat N_i$ is graphical over $K$ and its potential normalized to $\widehat\beta_i$ is
    \begin{equation}\label{mc:eq:refit-est}
        \widehat f_i=f_i-e_i\bigl(c_i+\ell_{a_i}+q_{A_i}\bigr)+O(e_i^2)\qquad\text{in }C^2(K).
    \end{equation}
\end{lem}

\subsection{Proof of Proposition~\ref{mc:prop:improvement}}
We can now prove Proposition~\ref{mc:prop:improvement} by contradiction on $\epsilon_*$. We take $C_0\gg1$ large and $\vartheta\ll1$ small, depending only on $\Sigma$ and $k$ (see \eqref{mc:eq:C0-choice} and \eqref{mc:eq:theta-choice}). They only involve bounds which hold for every harmonic blow-up limit $h$ in the previous lemmas, so they can be imposed before the contradiction argument starts.

\emph{Step 1.} Suppose that no $\epsilon_* > 0$ works, then there is a sequence of admissible currents $N_i$ with errors $e_i\searrow0$ for which the conclusion fails. By Proposition~\ref{mc:prop:compactness}, we obtain a subsequential blow-up limit $h$ and by Lemma~\ref{mc:lem:expansion} it has the expansion $h=c+\ell_a+q_A+h_+$. Define $\widehat N_i$ and $\widehat\beta_i$ by \eqref{mc:eq:fit-def}, \eqref{mc:eq:refit-beta} with these $a$, $A$, $c$ for all $i$. By \eqref{mc:eq:h-bounds} and \eqref{mc:eq:quad-split}, there is $C_0$ depending only on $\Sigma$ and $k$ such that
\begin{equation}\label{mc:eq:C0-choice}
    |a|+|A|\leq C_0/2,
\end{equation}
then the translation $e_ia$ and the rotation $e_iA$ defining $\widehat N_i$ satisfy \eqref{mc:eq:fit-size}. We claim $N_i'=\vartheta^{-1}\widehat N_i$ is admissible with error at most $qe_i$ for large $i$, which gives a contradiction.

\emph{Step 2.} By Proposition~\ref{mc:prop:propagation}(a), for every compact $K'\subset\mfC\cap B_{\rho_0}\setminus S$ and $i$ sufficiently large, $N_i$ is graphical over $K'$ with $\norm{f_i}_{C^4(K')}\leq Ce_i$, so Lemma~\ref{mc:lem:chart-refit} applies on every compact $K\subset\mfC\cap B_{\rho_0}\setminus S$, thus $\widehat N_i$ is graphical over $K$. Together with Proposition~\ref{mc:prop:compactness}(i),
\[
    \frac{\widehat f_i}{e_i} = \frac{f_i}{e_i}-c-\ell_{a}-q_{A} +O(e_i)\longrightarrow h-c-\ell_a-q_A=h_+\qquad\text{in }C^2(K).
\]
Similarly, on every compact $K\subset\mfC\cap B_{\rho_0}\setminus S$, by \eqref{mc:eq:CLidentities}, we also have
\[
    \frac{\widehat\beta_i}{e_i}\longrightarrow \cB h_+,\qquad \frac{\widehat y_i}{e_i}\longrightarrow -\nabla_xh_+.
\]
As in the proof of Proposition~\ref{mc:prop:compactness}(ii), the non-graphical tube shrinks in volume so has a uniformly shrinking contribution to the $L^2$ norm, so these convergences also hold in $L^2(\widehat N_i\cap B_{4\vartheta})$.

\emph{Step 3.} Let $\widehat F_i$, $\widehat B_i$ and $\widehat Y_i$ be the three terms of the error of $\widehat N_i$ at scale $\vartheta$. By Step 2,
\[
    \widehat F_i^2=(2\vartheta)^{-n-4}\norm{\widehat f_i}^2_{L^2(\mfC\cap B_{2\vartheta}\cap\{r>2\tau\vartheta\})}
    \leq e_i^2\,(2\vartheta)^{-n-4}\norm{h_+}^2_{L^2(\mfC\cap B_{2\vartheta})}+o(e_i^2),
\]
for $i$ sufficiently large, and in the same way
\[
    \widehat B_i^2\leq e_i^2(4\vartheta)^{-n-4}\norm{\cB h_+}^2_{L^2(\mfC\cap B_{4\vartheta})}+o(e_i^2),\qquad
    \widehat Y_i^2\leq e_i^2(4\vartheta)^{-n-2}\norm{\nabla_xh_+}^2_{L^2(\mfC\cap B_{4\vartheta})}+o(e_i^2).
\]
With \eqref{mc:eq:h-bounds}, we can apply Lemma~\ref{mc:lem:expansion}(iii) to $h$. Hence \eqref{mc:eq:linear-decay} with $s=\vartheta$ gives
\[
    \cE(N_i',1)^2=\cE(\widehat N_i,\vartheta)^2\leq\widehat F_i^2+\widehat B_i^2+\widehat Y_i^2\leq C^2\vartheta^{2\gamma}e_i^2+o(e_i^2),
\]
with $C$ depending only on $\Sigma$ and $k$. We may choose $\vartheta$ so that
\begin{equation}\label{mc:eq:theta-choice}
    0<\vartheta<\tfrac1{64},\qquad C\vartheta^\gamma<\tfrac q2.
\end{equation}
Then $\cE(N_i',1)<qe_i$ for large $i$, contradicting the choice of $N_i$.
\qed

\section{Iteration and the proof of the main theorem}\label{mc:sec:iteration}

\subsection{Iteration at a single point}

We now iterate Proposition~\ref{mc:prop:improvement}. Let
\[
    \sigma_0=\frac{\log q}{\log\vartheta}>0,\qquad\alpha=\frac{\sigma_0}2\in(0,\tfrac12),
\]
so that $q^j=(\vartheta^j)^{\sigma_0}$. The iteration starts from an admissible current $M$, about which we know nothing except that its error is small. It produces a singular point of $M$ with tangent cone a rotation of $\mfC$, and a description of $M$ near this point.

\begin{rk}  
    The exponent $\sigma_0$ is the rate at which the error decays per unit of $\log$-scale from Proposition~\ref{mc:prop:improvement}: each step multiplies the error by $q$ while shrinking the scale by $\vartheta$. Heuristically, $\sigma_0$ can be made close to $\gamma$, since the contraction comes from the modes of degree at least $2+\gamma$, which contribute $s^\gamma$ to the error at scale $s$. Indeed, \eqref{mc:eq:theta-choice} says $q>2C\vartheta^\gamma$, and taking logarithms, with $\log\vartheta<0$, gives
\[
    \sigma_0=\frac{\log q}{\log\vartheta}<\gamma-\frac{\log(2C)}{\log(1/\vartheta)}.
\]
So $\sigma_0<\gamma$ whenever $2C\geq1$. If one lets $q$ depend on $\vartheta$, say $q=4C\vartheta^\gamma$, then $\sigma_0=\gamma-\log(4C)/\log(1/\vartheta)\to\gamma$ as $\vartheta\to0$. We fixed $q=\frac14$ to avoid technicality; compare Remark~\ref{lr:rk:qualifications}. 
\end{rk}

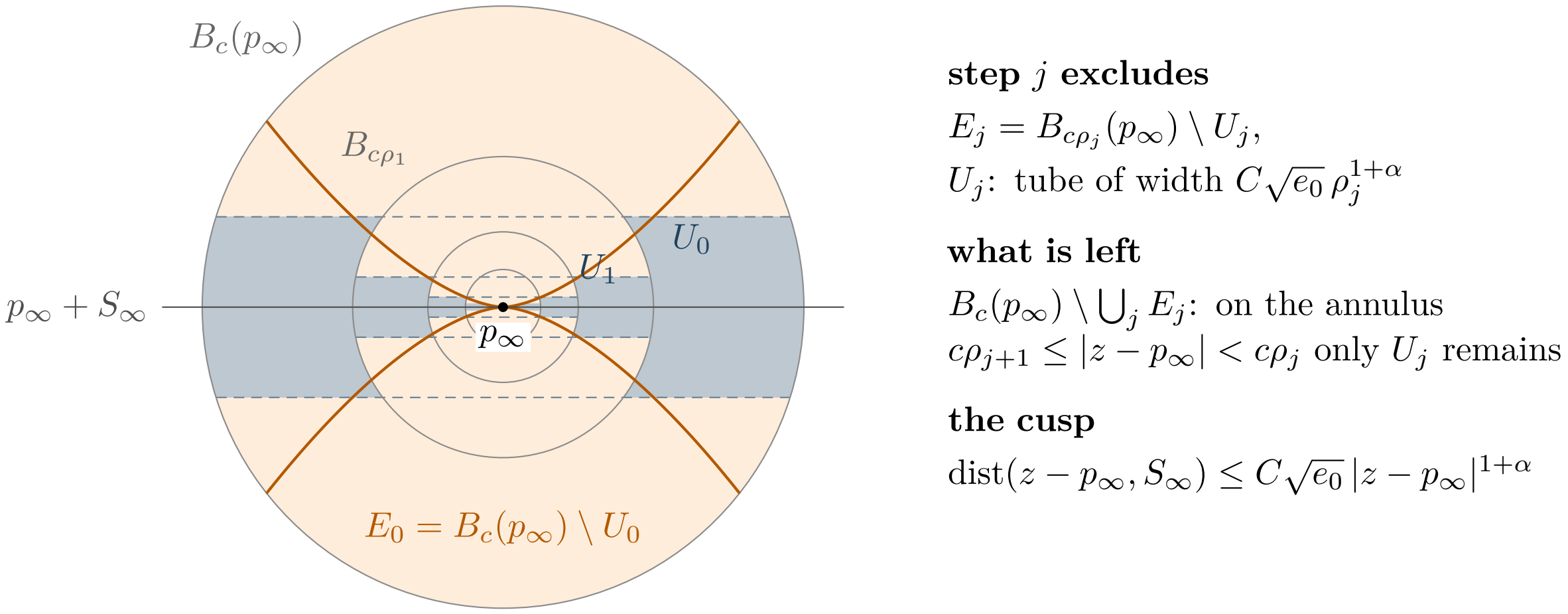
\begin{figure}[ht]
    \centering
    \begin{tikzpicture}[x=1cm,y=1cm,font=\small,>=Stealth]
        \fill[orange!14] (0,0) circle (3);
        \foreach \R/\w in {3/.90,1.5/.30,.75/.10,.375/.035} {
            \begin{scope}
                \clip (-\R,-\w) rectangle (\R,\w);
                \fill[proofblue!30,even odd rule] (0,0) circle (\R) (0,0) circle ({\R/2});
            \end{scope}
        }
        \fill[proofblue!30] (-.19,-.012) rectangle (.19,.012);
        \foreach \R/\w in {3/.90,1.5/.30,.75/.10} {
            \pgfmathsetmacro{\xx}{sqrt(\R*\R-\w*\w)}
            \draw[proofblue!70,densely dashed] (-\xx,\w)--(\xx,\w);
            \draw[proofblue!70,densely dashed] (-\xx,-\w)--(\xx,-\w);
        }
        \foreach \R in {3,1.5,.75,.375} \draw[black!45] (0,0) circle (\R);
        \foreach \sx/\sy in {1/1,-1/1,1/-1,-1/-1}
            \draw[orange!70!black,thick,domain=0:2.36,samples=60] plot ({\sx*\x},{\sy*.47*pow(\x,1.6)});
        \draw[black!70] (-3.4,0) node[left] {$p_\infty+S_\infty$}--(3.4,0);
        \fill[black] (0,0) circle (1.4pt);
        \node[below=3pt,fill=white,inner sep=1pt] at (0,-.04) {$p_\infty$};
        \node[black!60,anchor=south east] at (128:3) {$B_{c}(p_\infty)$};
        \node[black!60,anchor=south east] at (122:1.5) {$B_{c\rho_1}$};
        \node[proofblue!90!black,anchor=west] at (1.55,.68) {$U_0$};
        \node[proofblue!90!black,anchor=west] at (.62,.38) {$U_1$};
        \node[orange!70!black] at (0,-2.2) {$E_0=B_{c}(p_\infty)\setminus U_0$};
        \node[anchor=north west,align=left,text width=6.2cm] at (4.3,2.6)
          {\textbf{step $j$ excludes}\\[3pt]
           $E_j=B_{c\rho_j}(p_\infty)\setminus U_j$,\\[2pt]
           $U_j$: tube of width $C\sqrt{e_0}\,\rho_j^{1+\alpha}$\\[8pt]
           \textbf{what is left}\\[3pt]
           $B_c(p_\infty)\setminus\bigcup_jE_j$: on the annulus\\
           $c\rho_{j+1}\leq|z-p_\infty|<c\rho_j$ only $U_j$ remains\\[8pt]
           \textbf{the cusp}\\[3pt]
           $\dist(z-p_\infty,S_\infty)\leq C\sqrt{e_0}\,|z-p_\infty|^{1+\alpha}$};
    \end{tikzpicture}
    \caption{Proof of Proposition~\ref{mc:prop:center}(ii), (iii), and (iv). Each step $j$ excludes the singular set from $E_j$, the part of the ball $B_{c\rho_j}(p_\infty)$ outside the tube $U_j$ (dashed); the union of the $E_j$ is shaded orange. After all the exclusions, what is left (blue) is a staircase contained in a cusp around the axis $p_\infty+S_\infty$ (solid curve).}
    \label{mc:fig:cusp}
\end{figure}

\begin{prop}[A singular point in a prescribed slice]\label{mc:prop:center}
    There are constants $C$, $c_*\in(0,1/10)$ and $\epsilon_{\mathrm c}>0$, depending only on $\Sigma$ and $k$, with the following property. Let $M$ be admissible with error $e_0\leq\epsilon_{\mathrm c}$. Then there are a point $p_\infty\in T$ and a rotation $G_\infty\in SU(n)$ with
    \[
        |p_\infty|+\norm{G_\infty-I}\leq Ce_0,
    \]
    such that, writing $D_\infty=G_\infty\mfC$ and $S_\infty=G_\infty S$:
    \begin{enumerate}
        \item[\textup{(i)}] \textup{(Tangent cone.)} $\rho^{-1}(M-p_\infty)\to D_\infty$ as $\rho\to0$, as currents and as varifolds on compact sets. In particular $p_\infty$ is a singular point of $M$ with unique tangent cone $D_\infty$.
        \item[\textup{(ii)}] \textup{(Flatness of the singular set.)} For $0<r<c_*$,
            \begin{equation}\label{mc:eq:singular-flatness}
                \sup_{z\in\sing M\cap B_r(p_\infty)}
                \dist(z-p_\infty,S_\infty)
                \leq C\sqrt{e_0}\,r^{1+\alpha}.
            \end{equation}
        \item[\textup{(iii)}] \textup{(Uniqueness.)} $p_\infty$ is the only singular point of $M$ in $T\cap B_{c_*}$.
        \item[\textup{(iv)}] \textup{(Annular graphs.)} For $0<\rho<c_*$ the current $G_\infty^{-1}\rho^{-1}(M-p_\infty)$ is graphical over $\mfC\cap B_2\cap\{r>\tfrac14\}$, in the sense of Section~\ref{sec:graphs}, and its potential $f_\rho$ satisfies
            \begin{equation}\label{mc:eq:annular-rate}
                r^{-1}|\dd f_\rho|+|D^2f_\rho|\leq C\,e_0\,\rho^{\sigma_0}\qquad\text{on }\mfC\cap B_2\cap\{r>\tfrac14\}.
            \end{equation}
    \end{enumerate}
\end{prop}
\begin{proof}
    The constants $c_*$ and $\epsilon_{\mathrm c}$ depend only on $\Sigma$ and $k$: $c_*$ is fixed in the proof of (iii) in terms of the radius $c_0$ of Proposition~\ref{mc:prop:propagation}(b), and $\epsilon_{\mathrm c}\leq\min\{\epsilon_*,\epsilon_1\}$ is decreased a finite number of times below, each time by a condition which involves only $C_0$, $\vartheta$ and the constants of Proposition~\ref{mc:prop:propagation}.

    \emph{The iteration.} Put $N_0=M$, $p_0=0$, $G_0=I$ and $\rho_j=\vartheta^j$. Suppose that
    \[
        N_j=\rho_j^{-1}G_j^{-1}(M-p_j)
    \]
    is admissible with error $0<e_j\leq\epsilon_*$, and that $\norm{G_j-I}\leq1/10$. Proposition~\ref{mc:prop:improvement}, with the translation taken in the tilted complement $G_j^{-1}T$ as in Remark~\ref{rk:tilted}, gives $a_j\in G_j^{-1}T$ and $A_j\in\mathfrak{su}(n)$ with $|a_j|+|A_j|\leq C_0e_j$. We set
    \begin{align}
        p_{j+1}&=p_j+\rho_jG_j a_j,\label{mc:eq:iteration-center}\\
        G_{j+1}&=G_j\exp(A_j),\label{mc:eq:iteration-rotation}\\
        N_{j+1}&=\rho_{j+1}^{-1}G_{j+1}^{-1}(M-p_{j+1})
        =\vartheta^{-1}\exp(-A_j)(N_j-a_j).\label{mc:eq:iteration-current}
    \end{align}
    Then $N_{j+1}$ is admissible with error $e_{j+1}\leq qe_j$. By induction,
    \begin{equation}\label{mc:eq:iteration-bounds}
        e_j\leq q^je_0,\qquad|a_j|+|A_j|\leq C_0\,q^je_0,
    \end{equation}
    and $\norm{G_j-I}\leq C\sum_{i<j}e_i\leq Ce_0<1/20$ if $\epsilon_{\mathrm c}$ is small, so the iteration can be continued as long as $e_j>0$. All the centers $p_j$ lie in $T$.

    If $e_j=0$ for some $j$, then $N_j=\mfC$ in $B_1$ by Proposition~\ref{mc:prop:converse}, that is, $M=p_j+G_j\mfC$ near $p_j$. In this case we stop and set $p_\infty=p_j$, $G_\infty=G_j$; all the assertions are then clear.
    
    If $e_j>0$ for all $j$, since $|p_{j+1}-p_j|\leq C_0\rho_je_j$ and $\norm{G_{j+1}-G_j}\leq Ce_j$, the centers converge to a point $p_\infty\in T$ and the rotations to some $G_\infty\in SU(n)$, with
    \begin{equation}\label{mc:eq:center-tail}
        |p_\infty-p_j|\leq C\rho_j\,e_j,\qquad\norm{G_\infty-G_j}\leq Ce_j.
    \end{equation}
    Intuitively, the first bound says that $p_\infty$ is close to $p_j$ at the scale $\rho_j$ at any step $j$.

    \emph{Proof of} (i). Since $e_j\to0$, Proposition~\ref{mc:prop:converse} gives $N_j\to\mfC$ in $B_1$. By \eqref{mc:eq:center-tail},
    \[
        \rho_j^{-1}(M-p_\infty)=G_jN_j+\frac{p_j-p_\infty}{\rho_j}\longrightarrow G_\infty\mfC=D_\infty
    \]
    in $B_1$. Since $\rho_j = \vartheta^j$ is geometric, we can easily pass to all sequences because any sequence differs from a subsequence of $\rho_j$ only by uniformly bounded dilations. Let $\rho_i'\downarrow0$, choose $j_i$ with $\vartheta\rho_{j_i}\leq\rho_i'\leq\rho_{j_i}$, and put $\lambda_i=\rho_i'/\rho_{j_i}\in[\vartheta,1]$. Then $\rho_i'^{-1}(M-p_\infty)$ is the dilation of $\rho_{j_i}^{-1}(M-p_\infty)$ by the factor $\lambda_i^{-1}$. Along a subsequence $\lambda_i\to\lambda\in [\vartheta,1]$, and we obtain convergence to $\lambda^{-1}D_\infty=D_\infty$. This argument shows that every subsequence of $\rho_i'^{-1}(M-p_\infty)$ has a further subsequence converging to $D_\infty$, so the entire sequence must converge to $D_\infty$.

    \emph{Proof of} (ii), (iii), and (iv). Let $c_0$ be as in Proposition~\ref{mc:prop:propagation}(b), $c=c_0/4$ and $c_*=c_0/100$. Applied to $N_j$, Proposition~\ref{mc:prop:propagation}(a)(b) says that in $B_{c_0\rho_j}(p_j)$ the current $M$ is graphical outside the tube of radius $C\rho_j\sqrt{e_j}$ around the axis $p_j+G_jS$ of step $j$, and the singular points of $M$ lie within this tube. By \eqref{mc:eq:center-tail}, the center and axis of step $j$ are within $C\rho_je_j$ of the limiting ones, so after decreasing $\epsilon_{\mathrm c}$ we have $B_{c\rho_j}(p_\infty)\subset B_{c_0\rho_j}(p_j)$, and step $j$ excludes the singular set from
    \[
        E_j=B_{c\rho_j}(p_\infty)\setminus U_j,\qquad U_j=\bigl\{z:\dist(z-p_\infty,S_\infty)\leq C\sqrt{e_j}\,\rho_j\bigr\},
    \]
    where the radius of the tube is at most $C\sqrt{e_0}\,\rho_j^{1+\alpha}$ by $e_j\leq q^je_0$ and $q^{j/2}=\rho_j^\alpha$.
    Therefore, $\sing M\cap B_c(p_\infty)$ is contained in $B_c(p_\infty)\setminus\bigcup_jE_j$ so it lies in the cusp
    \[
        \{z: \dist(z-p_\infty,S_\infty)\leq C\sqrt{e_0}\,|z-p_\infty|^{1+\alpha}\}
    \]
    around $p_\infty+S_\infty$ (Figure~\ref{mc:fig:cusp}), and $M$ is graphical outside the cusp. This gives (ii) and graphicality of (iv). $p_\infty$ is the only point in the intersection of the slice $T$ with the cusp, so (iii) is also proved.

    The $C^1$-graphical bound in (iv) follows from Proposition~\ref{mc:prop:propagation}(a) applied at each step, which gives a bound $Ce_i$, and passing to the frame of $p_\infty$ and $G_\infty$, which by \eqref{mc:eq:center-tail} only changes the $C^1$ norm bound by $Ce_i$. Then $e_i\leq q^ie_0=\rho_i^{\sigma_0}e_0$ gives \eqref{mc:eq:annular-rate}.
\end{proof}

\subsection{Proof of the main theorem}\label{lr:sec:graph}\label{sec:proof-main}
We now run the iteration simultaneously at every point of the axis. Items (1)--(4) of the following theorem follow directly from Proposition~\ref{mc:prop:center}, applied at every point of the axis; (5) and (6) follow from them by short arguments. The theorem is an expanded form of Theorem~\ref{lr:thm:main}, which follows from it at the end of this section.

For the only time in the main exposition of the paper, we normalize the rotations as follows. Let $H$ be the stabilizer of $\mfC$ as in Lemma~\ref{mc:lem:stable-cylinder}, and let $\mathfrak m$ be the orthogonal complement of $\mathfrak h$ in $\mathfrak{su}(n)$ for the inner product $-\tr(XY)$. There is $\delta_H>0$, small enough depending only on $\Sigma$ and $k$, such that $\theta\mapsto\exp(\theta)\mfC$ is a diffeomorphism from $\mathfrak m\cap B_{\delta_H}$ onto a neighborhood of $\mfC$ in the orbit $SU(n)\mfC$. So every rotated cylinder $G\mfC$ with $\norm{G-I}$ sufficiently small is $\exp(\theta)\mfC$ for a unique small $\theta\in\mathfrak m$, and $|\theta|\leq C\norm{G-I}$. Recall that $\rho_*=1/100$; since this is a fixed number, we absorb its powers into the constants.

\begin{thm}[Theorem~\ref{lr:thm:main}, expanded version]\label{mc:cor:uniform-output}
    There are constants $C$, $\varepsilon_{\mathrm u}>0$, $r_*>0$ and $0<b<r_*$, depending only on $\Sigma$ and $k$, such that the following holds. Let $0<\varepsilon\leq\varepsilon_{\mathrm u}$, and let $N$ be an exact special Lagrangian current in $B_2$ which is $\varepsilon$-close to $\mfC$. Then for every $u\in\overline B{}^k_{3/2}\subset S$:
    \begin{enumerate}
        \item \textup{(Singular points and tangent cones.)} There are a point $p(u)\in\sing N\cap(u+T)$ and a unique $\theta_u\in\mathfrak m$ with $|\theta_u|<\delta_H$ such that, with $G_u=\exp(\theta_u)$, $D_u=G_u\mfC$ is the unique tangent cone of $N$ at $p(u)$; in particular $N$ has density $\Theta_0$ at $p(u)$. Moreover,
            \begin{equation}\label{mc:eq:uniform-centers}
                |p(u)-u|\leq C\varepsilon<b/4,\qquad\norm{G_u-I}\leq C|\theta_u|\leq C\varepsilon.
            \end{equation}
        \item \textup{(Uniqueness and coverage.)} The point $p(u)$ is the only singular point of $N$ in $(u+T)\cap B_{r_*}(u)$; in particular, it is the only singular point in the slice $u+T$ at distance less than $b$ from $S$. Moreover, with $Q=B^k_{3/2}\times B^T_b$,
            \begin{equation}\label{mc:eq:uniform-coverage}
                \sing N\cap Q=\{p(u):u\in B^k_{3/2}\},\qquad
                \sing N\cap B_{3/2}=\{p(u):u\in B^k_{3/2}\}\cap B_{3/2},
            \end{equation}
            and in particular $\sing N\cap B_1=\{p(u):u\in B^k_{4/3}\}\cap B_1$, as in \eqref{lr:eq:sing-graph}.
        \item \textup{(Flatness of the singular set.)} Let $S_u=G_uS$. For $0<r<r_*$,
            \begin{equation}\label{mc:eq:flat-input}
                \sup_{z\in\sing N\cap B_r(p(u))}\dist(z-p(u),S_u)\leq C\sqrt\varepsilon\,r^{1+\alpha}.
            \end{equation}
        \item \textup{(Annular graphs.)} For $0<\rho<r_*$ the current $G_u^{-1}\rho^{-1}(N-p(u))$ is graphical over $\mfC\cap B_2\cap\{r>\tfrac14\}$, and its potential $f_{u,\rho}$ satisfies
            \begin{equation}\label{mc:eq:annular-input}
                r^{-1}|\dd f_{u,\rho}|+|D^2f_{u,\rho}|\leq C\,\varepsilon\,\rho^{\sigma_0}\qquad\text{on }\mfC\cap B_2\cap\{r>\tfrac14\}.
            \end{equation}
        \item \textup{($C^{1,\alpha}$ singular set.)} Let $g(u)=p(u)-u\in T$, and write $S_u=\graph A_u$ with $A_u:S\to T$ linear. Then $g$ is of class $C^{1,\alpha}$, $Dg(u)=A_u$, the tangent space of $\sing N$ at $p(u)$ is $S_u$, and
            \[
                \norm{g}_{C^1(B^k_{4/3})}\leq C\varepsilon,\qquad
                [Dg]_{C^{0,\alpha}(B^k_{4/3})}\leq C\sqrt\varepsilon.
            \]
        \item \textup{(H\"older continuity of the tangent cones.)} For $u,v\in B^k_{4/3}$,
            \[
                |\theta_u-\theta_v|\leq C\sqrt\varepsilon\,|u-v|^\alpha;
            \]
            in particular $[G]_{C^{0,\alpha}(B^k_{4/3})}\leq C\sqrt\varepsilon$.
    \end{enumerate}
    If moreover $0\in\sing N$ and the tangent cone of $N$ at $0$ is $\mfC$ itself, then $g(0)=0$ and $Dg(0)=0$.
\end{thm}

The radii in this statement play different roles. The current is given on $B_2$, and is $\varepsilon$-close to $\mfC$ on $B_{3/2}$. The iteration is started at the points of $\overline B{}^k_{3/2}$, which is possible because $B_{10\rho_*}(u)\subset B_2$ for these $u$. The regularity statements (5) and (6) are proved on the smaller disk $B^k_{4/3}$, so that nearby points can be compared, and $B_1$ is the ball of the final statement.

\begin{figure}[ht]
    \centering
    \begin{tikzpicture}[x=1.45cm,y=1.45cm,font=\small,>=Stealth]
        \begin{scope}[rotate=8.53]
            \fill[black!10,rounded corners=3pt] (-.25,1.45) rectangle (.25,2.75);
            \fill[black!10,rounded corners=3pt] (-.25,-2.75) rectangle (.25,-1.45);
        \end{scope}
        \begin{scope}[shift={(.35,.0623)},rotate=11.65]
            \fill[black!10,rounded corners=3pt] (-.25,1.45) rectangle (.25,2.75);
            \fill[black!10,rounded corners=3pt] (-.25,-2.75) rectangle (.25,-1.45);
        \end{scope}
        \begin{scope}[rotate=8.53]
            \fill[orange!35] (-.13,1.575) rectangle (.13,2.625);
            \fill[orange!35] (-.13,-2.625) rectangle (.13,-1.575);
            \draw[black!40,densely dotted] (0,0) circle (2.1);
            \fill[orange!12,domain=-1.6:1.6,samples=50] plot (\x,{.15*pow(abs(\x),1.6)})--plot[domain=1.6:-1.6] (\x,{-.15*pow(abs(\x),1.6)})--cycle;
            \draw[proofblue] (-2.4,0)--(2.2,0);
            \draw[proofblue!60,dashed] (-2.1,-.63)--(2.1,.63);
            \draw[proofblue!60,dashed] (-2.1,.63)--(2.1,-.63);
            \node[proofblue,anchor=east] at (-2.4,0) {$p(u)+S_u$};
            \node[black!70,anchor=east] at (-.3,2.1) {$U$};
        \end{scope}
        \begin{scope}[shift={(.35,.0623)},rotate=11.65]
            \draw[proofblue!80,thick] (-.13,1.575) rectangle (.13,2.625);
            \draw[proofblue!80,thick] (-.13,-2.625) rectangle (.13,-1.575);
            \fill[orange!12,domain=-1:1,samples=40] plot (\x,{.15*pow(abs(\x),1.6)})--plot[domain=1:-1] (\x,{-.15*pow(abs(\x),1.6)})--cycle;
            \draw[proofblue] (-1.4,0)--(1.9,0);
            \draw[proofblue!60,dashed] (-1.4,-.42)--(1.6,.48);
            \draw[proofblue!60,dashed] (-1.4,.42)--(1.6,-.48);
            \node[proofblue,anchor=west] at (1.9,0) {$p(v)+S_v$};
        \end{scope}
        \draw[very thick,orange!70!black,domain=-1.15:1.6,samples=50] plot (\x,{.15*\x+.08*\x*\x});
        \fill[black] (0,0) circle (1.5pt);
        \node[below=3pt,fill=white,inner sep=1pt] at (-.05,-.06) {$p(u)$};
        \fill[black] (.35,.0623) circle (1.5pt);
        \node[above=4pt,fill=white,inner sep=1pt] at (.42,.09) {$p(v)$};
        \node[black!55,anchor=south west] at (50:2.15) {$|X-p(u)|=r$};
        \node[anchor=west,align=left,text width=4.8cm,font=\footnotesize] at (4.05,-.2)
          {\textbf{singular set} (thick): in the cusps around $p(u)+S_u$ and $p(v)+S_v$ (light), see (3)\\[5pt]
           \textbf{annular graphs}: outside the dashed cones, $N$ is a graph over $p(u)+D_u$, resp.\ $p(v)+D_v$, see (4)\\[5pt]
           \textbf{comparison}: $U$ (grey) is a slightly larger neighborhood of $p(u)+G_u\mathcal A_r$ (shaded) and $p(v)+G_v\mathcal A_r$ (outlined)};
    \end{tikzpicture}
    \caption{Proof of Theorem~\ref{mc:cor:uniform-output}(6). The singular point $p(v)$ lies in the cusp around the axis $p(u)+S_u$, so its distance to $p(u)+S_u$ is $O(\sqrt\varepsilon\,|u-v|^{1+\alpha})$. On $U$, a slightly larger neighborhood of $p(u)+G_u\mathcal A_r$ and $p(v)+G_v\mathcal A_r$ at the scale $r=K|u-v|$, $N$ is a graph over both $p(u)+D_u$ and $p(v)+D_v$; comparing positions and tangent planes there shows that $D_u$ and $D_v$ are $C\sqrt\varepsilon\,|u-v|^\alpha$-close.}
    \label{lr:fig:cone-comparison}
\end{figure}
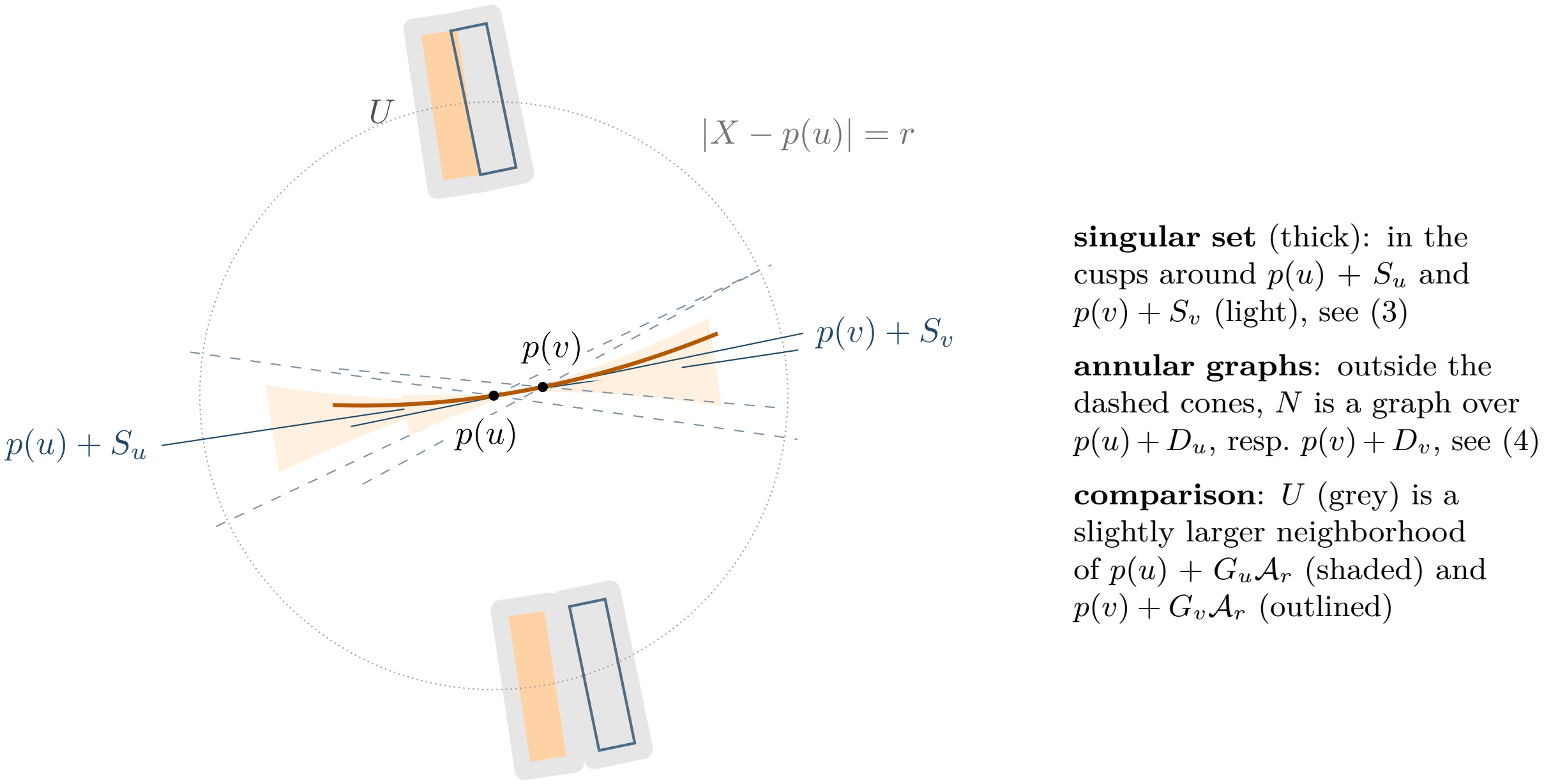

\begin{proof}
    Let $C,c_*,\epsilon_{\mathrm c}$ be as in Proposition~\ref{mc:prop:center}, and let $r_*=c_*\rho_*$. The constants $b$ and $\varepsilon_{\mathrm u}$ depend only on $\Sigma$ and $k$; we take $b=r_*/2$, so that the slice uniqueness of Proposition~\ref{mc:prop:center}(iii) applies in $Q$, and then $\varepsilon_{\mathrm u}\leq\min\{\epsilon_{\mathrm c},\epsilon_1\}$ so that all singular points near the axis are within $b/4$ of it. In the proofs of (5) and (6), $\varepsilon_{\mathrm u}$ is decreased a finite number of times, each time so that a quantity bounded by $C\sqrt\varepsilon$ falls below a fixed number.

    \emph{Proof of} (1)--(4). By Definition~\ref{mc:def:close}(a), for every $u\in\overline B{}^k_{3/2}$ the current $N_u=\rho_*^{-1}(N-u)$ is admissible with error at most $\varepsilon\leq\epsilon_{\mathrm c}$. Apply Proposition~\ref{mc:prop:center} to $M=N_{u}$, and let $\widetilde p(u)$ and $\widetilde G_u$ be the resulting point and rotation. Then $p(u)=u+\rho_*\widetilde p(u)$ lies in $u+T$, and (1), the first part of (2), (3), and (4) are the conclusions of the proposition, rescaled by $\rho_*$, with $\widetilde G_u$ in place of $G_u$. Since $\norm{\widetilde G_u-I}\leq C\varepsilon$, after decreasing $\varepsilon_{\mathrm u}$ there is a unique $\theta_u\in\mathfrak m$ with $|\theta_u|<\delta_H$ and $\exp(\theta_u)\mfC=\widetilde G_u\mfC$, and $|\theta_u|\leq C\varepsilon$. Then $G_u=\widetilde G_uh$ for some $h\in H$. As $h$ preserves $\mfC$, (3) and (4) hold for $G_u$ as well. Since the constants in Proposition~\ref{mc:prop:center} do not depend on $M$, the constants in (1)--(4) do not depend on $u$ or $N$.

    Decrease $\varepsilon_{\mathrm u}$ so that $C\rho_*\sqrt{\varepsilon_{\mathrm u}}<b/4$ for the constant of Corollary~\ref{mc:cor:sing-tube}. Then the second part of (2) follows from the first part: Corollary~\ref{mc:cor:sing-tube} says $\sing N\cap B_{3/2} = \sing N\cap B_{3/2}\cap Q$.

    \emph{Proof of} (5). By (2), $\sing N\cap Q$ is the graph of $g$, and by (3), near every $p(u)$, the graph of $g$ has tangent plane $S_u$ and lies in the $C^{1,\alpha}$-bounded cusp $\dist(z-p(u),S_u)\leq C\sqrt\varepsilon\,|z-p(u)|^{1+\alpha}$ around $p(u)+S_u$ (Figure~\ref{mc:fig:cusp}). Since all $S_u$ are almost parallel to $S$, $g$ has the desired uniform $C^{1,\alpha}$ bound for all $u\in B^k_{4/3}$. Here, we crucially use the uniformity of the cusp constant $C$ in \eqref{mc:eq:flat-input}.

    \emph{Proof of} (6). We compare $D_u$ and $D_v$ by presenting one as a graph over the other. It suffices to restrict to a subset $\mathcal A$ of the regular part of $\mfC$ that generates the entire cylindrical cone via dilation and transverse dilation, because any small rotation $\exp(\theta)\mfC$, $\theta\in\mathfrak m$, of $\mfC$ is uniquely determined by its graph over $\mfC$ near $\mathcal A$. Let $h=|u-v|$ be small and $r=Kh$, with $K$ a large fixed constant, and let
    \[
        \mathcal A =\{(x,z')\in\mfC:|x|\leq\tfrac1{16},\ \tfrac34\leq|z'|\leq\tfrac54\},\quad \mathcal A_r= r\mathcal A
    \]
    Let $U$ be a neighborhood of both $p(u)+G_u\mathcal A_r$ and $p(v)+G_v\mathcal A_r$ that lies in the annular region of (4) applied to $u$ and $v$ at scale $r$. We measure normal graphs over cones at scale $r$ by the scale-invariant $C^1$ norm $r^{-1}|\phi|+|D\phi|$ of the graphing section $\phi$ (Figure~\ref{lr:fig:cone-comparison}). Then:
    \begin{enumerate}[label=\textup{(\Alph*)}]
        \item $N\cap U$ is a graph over $p(v)+D_v$ of size $C\varepsilon r^{\sigma_0}$, by (4) at $p(v)$ and scale $r$; this applies because $U$ lies in the annular region of (4) around $p(v)$;
        \item $N\cap U$ is a graph over $p(u)+D_u$ of size $C\varepsilon r^{\sigma_0}$, by (4) at $p(u)$ and scale $r$;
        \item $\dist\bigl(p(u)-p(v),S_u\bigr)\leq C\sqrt\varepsilon\,h^{1+\alpha}$, by (3) at $u$. So the cone $p(u)-p(v)+D_u$ is a graph over $D_u$ with scale-invariant $C^1$ norm in $\mathcal A_r$ of size $r^{-1}C\sqrt\varepsilon\,h^{1+\alpha}\leq C\sqrt\varepsilon\,h^\alpha$.
    \end{enumerate}
    Translating by $-p(v)$, (A) and (B) imply $p(u)-p(v) + D_u$ is a graph over $D_v$. Together with (C), we get $D_u$ is a graph over $D_v$ near $G_u\mathcal A_r$ of size
    \[
        \delta\leq C\bigl(\underbrace{\varepsilon\,r^{\sigma_0}}_{\text{(A)}}+\underbrace{\varepsilon\,r^{\sigma_0}}_{\text{(B)}}+\underbrace{\sqrt\varepsilon\,h^\alpha}_{\text{(C)}}\bigr)\leq C\sqrt\varepsilon\,h^\alpha,
    \]
    since $\sigma_0=2\alpha$. We use scale-invariant norms, so $D_u$ is a graph over $D_v$ near $G_u\mathcal A$ with $C^1$ norm $\delta$. Recall that any small rotation $\exp(\theta)\mfC$, $\theta\in\mathfrak m$, of $\mfC$ is uniquely determined by its graph over $\mfC$ near $\mathcal A$, since $A\mapsto q_A$ is injective on $\mathfrak m$ (Lemma~\ref{mc:lem:stable-cylinder}). Since $h=|u-v|$, we get the desired estimate
    \[
        \norm{G_u-G_v}\leq C|\theta_u-\theta_v| \leq C\sqrt{\varepsilon}\,|u-v|^\alpha.
    \]
    For pairs farther apart, the bound trivially follows from $|\theta_u|+|\theta_v|\leq C\varepsilon$.

    Finally, if $0\in\sing N$, then $p(0)=0$ by the uniqueness in the slice $T$, that is, $g(0)=0$. If moreover the tangent cone at $0$ is $\mfC$, then $S_0=S$ and $Dg(0)=A_0=0$.
\end{proof}

Theorem~\ref{lr:thm:main} follows: given $\eta>0$, we can choose $\varepsilon\leq\varepsilon_{\mathrm u}$ so small that $C\sqrt\varepsilon<\eta$ for the constants $C$ of Theorem~\ref{mc:cor:uniform-output}. Next let $\mathcal U_\eta$ be the weak neighborhood of $\mfC$ on $B_2$ given by Proposition~\ref{mc:lem:weak-init} for this $\varepsilon$. Then every exact $N\in\mathcal U_\eta$ is $\varepsilon$-close to $\mfC$, and thus satisfies the conclusions of Theorem~\ref{mc:cor:uniform-output}, which contain those of Theorem~\ref{lr:thm:main}.

\appendix

\section{Mass bound and convergence for admissible currents}\label{app:mass}
In this appendix we prove Lemma~\ref{mc:lem:local-mass}(b) and Proposition~\ref{mc:prop:converse}. Throughout, admissible currents are normalized by a minimizing constant, so that Lemma~\ref{mc:lem:local-mass}(a) applies to them.

\begin{proof}[Proof of Lemma~\ref{mc:lem:local-mass}\textup{(b)}]
    Let $N$ be admissible with error $e$, and consider the vector field $V(X)=(0,z')$. Since $V=X-\sum_jx_j\partial_{x_j}-\sum_jy_j\partial_{y_j}$, \eqref{mc:eq:gradientprimitive} and Lemma~\ref{mc:lem:local-mass}(a) give
    \begin{equation}\label{mc:eq:transverse-tilt}
        \int_{N\cap B_2}|V^\perp|^2\leq
        C\int_{N\cap B_2}\bigl(|\nabla\beta|^2+|\nabla y|^2+|y|^2\bigr)\leq Ce^2.
    \end{equation}
    On the other hand, $\operatorname{div}_NV=m$ by \eqref{mc:eq:transverse-div}, since $N$ is Lagrangian.
    Choose cutoff functions $0\leq\zeta,\chi\leq1$, where $\zeta=\zeta(x,y)$ equals one for $|(x,y)|\leq3/2$ and vanishes for $|(x,y)|\geq8/5$, and $\chi=\chi(r)$ is nonincreasing, equals one for $r\leq1/4$ and vanishes for $r\geq1/2$. The function $\zeta^2\chi$ has compact support in $B_2$, and $D\zeta\cdot V=0$. The first variation formula for the vector field $\zeta^2\chi V$ and \eqref{mc:eq:transverse-div} give
    \begin{equation}\label{mc:eq:mass-test}
        m\int_N\zeta^2\chi
        =2\int_N\zeta\chi\, D\zeta\cdot V^\perp
        -\int\zeta^2\chi'(r)\frac{|V^T|^2}{r}.
    \end{equation}
    The first term on the right is at most $\frac m2\int_N\zeta^2\chi+C\int_{N\cap B_2}|V^\perp|^2$. The integrand of the second term is bounded and supported in $\{|(x,y)|\leq8/5,\ 1/4\leq r\leq1/2\}$, where $N$ is a graph over $\mfC$ with slope at most $\eta_*$ and so has bounded mass. Hence $\int_N\zeta^2\chi\leq C(1+e^2)\leq2C$ by \eqref{mc:eq:transverse-tilt}, since $e\leq1$ by admissibility. This bounds the mass of $N$ in $B_{3/2}\cap\{r\leq1/4\}$, and the rest of $B_{3/2}$ is covered by the graph.
\end{proof}

\begin{proof}[Proof of Proposition~\ref{mc:prop:converse}]
    By Lemma~\ref{mc:lem:local-mass}(b), a subsequence of $N_i$ converges in $B_{3/2}$ to an integral current $P$, and the measures $\cH^n\llcorner N_i$ converge to a Radon measure $\nu\geq\|P\|$, where $\|P\|$ is the mass measure of $P$. Testing against $\phi\operatorname{Re}\Omega$ with $\phi\geq0$ gives $\int\phi\,\dd\nu=P(\phi\operatorname{Re}\Omega)\leq\int\phi\,\dd\|P\|$. Hence $\nu=\|P\|$, the limit $P$ is calibrated, and the convergence also holds in the sense of varifolds. We show that $P=\mfC$ in $B_1$.

    On compact subsets of the graphical region the potentials $f_i$ have small slope and tend to zero in $L^2$, hence smoothly by Lemma~\ref{lem:interior}; so $P=\mfC$ there. Since $Y(N_i,1)\to0$, the support of $P$ lies in $\{y=0\}$. Passing to the limit in \eqref{mc:eq:transverse-tilt}, applied to $N_i$ with $e=e_i\to0$, shows that $V$ is tangent to $P$ almost everywhere, and for a current without boundary this implies $\mathcal L_VP=\partial(V\wedge P)+V\wedge\partial P=0$. After multiplying $V$ by a cutoff function which equals one on $B_{5/4}$, we conclude that $P$ is invariant, locally in $B_{5/4}$, under the dilations $(x,y,z')\mapsto(x,y,e^sz')$ of the transverse factor. Now let $X\in B_1$ with $0<r(X)<1/4$. The dilations move $X$ to a point with $r=3/8$ without changing $(x,y)$ and without leaving $B_{5/4}$, and $P=\mfC$ near that point. Since $\mfC$ is invariant under the same dilations, $P=\mfC$ near $X$. Thus $P=\mfC$ in $B_1\setminus S$, and $P$ has no mass on $S$ because $\dim S<n$.

    Every subsequential limit being $\mfC$, the whole sequence converges, and smooth convergence away from $S$ follows from Allard's theorem. The last statement is the case of a constant sequence.
\end{proof}

\section{A flux inequality for minimal currents}\label{app:flux}
In this appendix we prove the flux inequality used in the proof of Lemma~\ref{mc:lem:intrinsic-growth}. It holds for all minimal currents with a small singular set; the Lagrangian condition plays no role in it. Let $N$ be a stationary integral $n$-varifold in an open set $U$ with $\cH^{n-1}(\sing N)=0$; for instance, an area-minimizing integral current, whose singular set has dimension at most $n-2$~\cite{Almgren,DLSV}, and in particular a special Lagrangian current. The notation $d_p$, $I_s(p)$ and $A(s)$ of Section~\ref{mc:sec:weak-to-error} makes sense for such $N$.

\begin{lem}[Flux inequality for minimal currents]\label{mc:lem:flux}
    Let $N$ be as above, let $p\in N_{\reg}$, and let $\bar s>0$ with $\overline B_{\bar s}(p)\subset U$. Let $u$ be a smooth function on $U$ with $\Delta_Nu\geq2\lambda$ on $N_{\reg}$ for a constant $\lambda>0$, and suppose that $|\nabla_Nu|\leq2\mu(d_p)$ on $I_{\bar s}(p)$, for a continuous function $\mu\geq0$ on $[0,\bar s]$ which is positive on $(0,\bar s]$. Then for $0<s_0<s_1\leq\bar s$,
    \[
        A(s_1)\geq A(s_0)\exp\Bigl(\int_{s_0}^{s_1}\frac{\lambda}{\mu(\sigma)}\,\dd\sigma\Bigr).
    \]
\end{lem}

\begin{proof}
    Let $0<s<s+h\leq\bar s$, and let $\phi=\psi(d_p)$, where $\psi=1$ on $[0,s]$, $\psi=0$ on $[s+h,\infty)$, and $\psi$ is linear in between. Since $d_p$ is $1$-Lipschitz, $\phi$ is Lipschitz on $N_{\reg}$ with $|\nabla\phi|\leq1/h$, it is supported in $\overline B_{s+h}(p)\subset U$, and $\nabla\phi=0$ almost everywhere outside the shell $I_{s+h}(p)\setminus I_s(p)$, on which $|\nabla_Nu|\leq2\mu_h$ with $\mu_h=\max_{[s,s+h]}\mu$. Integrating $\Delta_Nu$ against $\phi$, with the cutoff argument recalled in~\cite[Lemma~2.13]{CL} near $\sing N$, which uses only $\cH^{n-1}(\sing N)=0$ and local mass bounds, we get
    \begin{equation}\label{mc:eq:exit-flux}
        2\lambda\,A(s)\leq2\lambda\int_N\phi\leq\int_N\phi\,\Delta_Nu=-\int_N\langle\nabla\phi,\nabla u\rangle\leq\frac{2\mu_h}h\bigl(A(s+h)-A(s)\bigr).
    \end{equation}
    The function $A$ is positive, since $p\in N_{\reg}$, and nondecreasing, hence differentiable almost everywhere. Letting $h\to0$ in \eqref{mc:eq:exit-flux} gives $A'(s)\geq\frac{\lambda}{\mu(s)}A(s)$ for almost every $0<s<\bar s$. Since $\log A$ is also nondecreasing, the integral of $(\log A)'$ over $[s_0,s_1]$ is at most its increment, and the lemma follows.
\end{proof}

\end{document}